\documentclass[11pt]{amsart}

\usepackage[a4paper,margin=0.9in]{geometry}
\usepackage{amsmath,amssymb,amsthm}
\usepackage{tikz-cd}
\usepackage{amscd}
\usepackage{mathrsfs}
\usepackage{xcolor}
\usepackage{comment}
\usepackage{hyperref}
\usepackage{booktabs}
\usepackage{longtable}
\usepackage{soul}

\newcommand{\A}{\mathcal{A}}
\newcommand{\B}{\mathcal{B}}
\newcommand{\C}{\mathcal{C}}

\newcommand{\E}{\mathcal{E}}
\newcommand{\G}{\mathcal{G}}
\newcommand{\Lc}{\mathcal{L}}
\newcommand{\Oc}{\mathcal{O}}
\newcommand{\Pc}{\mathcal{P}}

\newcommand{\Ab}{\mathbb{A}}
\newcommand{\QQ}{\mathbb{Q}}
\newcommand{\ZZ}{\mathbb{Z}}
\newcommand{\FF}{\mathbb{F}}
\newcommand{\PP}{\mathbb{P}}
\newcommand{\RR}{\mathbb{R}}
\newcommand{\fP}{\mathfrak{P}}
\newcommand{\fp}{\mathfrak{p}}

\DeclareMathOperator{\divi}{div}
\DeclareMathOperator{\Fr}{Fr}
\DeclareMathOperator{\Kum}{Kum}
\DeclareMathOperator{\red}{red}
\DeclareMathOperator{\Gal}{Gal}
\DeclareMathOperator{\pr}{pr}
\DeclareMathOperator{\Jac}{Jac}
\DeclareMathOperator{\rank}{rank}
\DeclareMathOperator{\GL}{GL}
\DeclareMathOperator{\tr}{tr}
\DeclareMathOperator{\Disc}{Disc}
\DeclareMathOperator{\im}{im}
\DeclareMathOperator{\End}{End}
\DeclareMathOperator{\Aut}{Aut}
\DeclareMathOperator{\Br}{Br}

\theoremstyle{plain}
\newtheorem{proposition}{Proposition}[section]
\newtheorem{lemma}[proposition]{Lemma}
\newtheorem{corollary}[proposition]{Corollary}
\newtheorem{theorem}[proposition]{Theorem}
\newtheorem{conjecture}[proposition]{Conjecture}

\theoremstyle{definition}
\newtheorem{definition}[proposition]{Definition}
\newtheorem{remark}[proposition]{Remark}
\newtheorem{notation}[proposition]{Notation}
\usepackage{url}

\title[Density of rational points on split Kummer surfaces]
{On the $p$-adic density of rational points on \\ split Kummer surfaces}
\author{Alexandros Konstantinou}
\address{Max Planck Institute for Mathematics, Vivatsgasse 7, 53111 Bonn, Germany}
\email{konstantinou@mpim-bonn.mpg.de}

\author{Giorgio Navone}
\address{Department of Mathematics, University College London, 25 Gordon Street, London WC1H 0AY, United Kingdom}
\email{giorgio.navone.22@ucl.ac.uk}

\author{Harry Spencer}
\address{School of Mathematical Sciences, University of Nottingham, University Park, Nottingham NG7 2RD, United Kingdom}
\email{harry.spencer@nottingham.ac.uk}
\date{}

\begin{document}

\begin{abstract}
    A conjecture of Skorobogatov predicts that a K3 surface over $\QQ$ with a rational point has its rational points dense in its $p$-adic points for all but finitely many primes $p$. For a non-CM elliptic curve $E$ over $\mathbb{Q}$, we show that $\Kum(E\times E)$ has this property, providing the first examples of K3 surfaces for which it holds unconditionally. For the CM curve given by $y^2=x^3-x$, we prove that the corresponding Kummer surface has this property for every prime $p$. Further, if $E$ is non-CM with trivial $2$-torsion, then we construct an infinite set of primes $S$ for which $\Kum(E\times E)(\QQ)$ is dense in $\prod_{p\in S}\Kum(E\times E)(\QQ_p)$.
\end{abstract}

\maketitle

\setcounter{tocdepth}{1}
\tableofcontents

\section{Introduction}

We study the question of when the rational points on a K3 surface over $\QQ$ are dense in its $p$-adic points. A conjecture of Skorobogatov predicts that this $p$-adic density should hold for all but finitely many primes whenever the surface has a rational point. To our knowledge, however, no single example has been proven to satisfy this prediction. We specialise to split Kummer surfaces $\Kum(E\times E)$, where $E/\QQ$ is an elliptic curve and $\Kum(E\times E)$ denotes the minimal desingularisation of the quotient of $E\times E$ by $[-1]$. In this setting, we establish density at all but finitely many primes for every non-CM elliptic curve $E$, and at every prime for one explicit example.

\subsection{Main results}\label{subsec:results}

Recall that $E/\QQ$ is said to be CM if $\End_{\overline{\QQ}}(E)\ne\ZZ$.

\begin{theorem}[= Corollary \ref{cor:main}]\label{thm:main}
    Let $E/\QQ$ be a non-CM elliptic curve. Then $\Kum(E\times E)(\QQ)$ is dense in $\Kum(E\times E)(\QQ_p)$ for all sufficiently large primes $p$.
\end{theorem}

In the absence of rational $2$-torsion, our methods further yield simultaneous density at an infinite set of primes.

\begin{theorem}[= Corollary \ref{cor:simultaneous}]\label{thm:simultaneous}
    Let $E/\QQ$ be a non-CM elliptic curve with $E(\QQ)[2]=\{\Oc\}$. Then there exists an infinite set of primes $S$ such that $\Kum(E\times E)(\QQ)$ is dense in $\prod_{p\in S}\Kum(E\times E)(\QQ_p)$ with respect to the product topology.
\end{theorem}

Finally, we exhibit a single CM curve for which we have $p$-adic density of the rational points on the corresponding Kummer surface at every prime.

\begin{theorem}[= Theorem \ref{thm:cm_example_body}]\label{thm:cm_example}
    Let $E/\QQ$ be the elliptic curve given by $y^2=x^3-x$. Then $\Kum(E\times E)(\QQ)$ is dense in $\Kum(E\times E)(\QQ_p)$ for all primes $p$.
\end{theorem}

\subsection{Relation to earlier work}

Our motivation comes from a conjecture of Skorobogatov concerning weak approximation for K3 surfaces. In general, for a smooth projective variety $X$ defined over $\QQ$, the rational points $X(\QQ)$ lie inside the $p$-adic points $X(\QQ_p)$ and the diagonal embedding yields
\[ X(\QQ) \subset X(\Ab_{\QQ})=\prod_{p \le \infty} X(\QQ_p), \]
where $\QQ_{\infty}$ denotes $\RR$. The adelic space $X(\Ab_{\QQ})$ can be endowed with the adelic topology, which coincides with the product topology since $X$ is proper. Assuming that $X(\QQ) \neq \varnothing$, we say that weak approximation holds if $X(\QQ)$ is dense in $X(\Ab_{\QQ})$. Weak approximation holds, for instance, for smooth proper $\QQ$-rational varieties, but may fail in general. The principal mechanism explaining such failures is the Brauer--Manin obstruction, introduced by Manin in his 1970 ICM address.

The idea is to define the Brauer--Manin set $X(\Ab_{\QQ})^{\Br}$, consisting of those adelic points that satisfy certain conditions imposed by the Brauer group of $X$, see \cite[\S13.3]{ColliotTheleneSkorobogatov2021} for a precise formulation. Class field theory shows that these conditions are always satisfied by the rational points $X(\QQ)$, leading to the sequence of inclusions
\[ X(\QQ) \subset X(\Ab_{\QQ})^{\Br} \subset X(\Ab_{\QQ}). \]

The Brauer--Manin set is closed in the adelic topology, and so contains the closure of $X(\QQ)$. Consequently, weak approximation fails whenever $X(\Ab_{\QQ})^{\Br} \subsetneq X(\Ab_{\QQ})$, in which case we say that there is a Brauer--Manin obstruction to weak approximation for $X$. For K3 surfaces over $\QQ$, Skorobogatov conjectured that the Brauer--Manin obstruction is the only obstruction to weak approximation.

\begin{conjecture}[Skorobogatov \cite{Skorobogatov2009}]\label{conj:Skorobogatov}
    If $X/\QQ$ is a K3 surface, then $\overline{X(\QQ)}=X(\Ab_\QQ)^{\Br}$.
\end{conjecture}

For such an $X$, the finiteness of $\Br(X)/\Br_0(X)$ \cite{SkorobogatovZarhin2008} implies that there exists a finite set of places $\Sigma$ such that
\[ X(\Ab_{\QQ})^{\Br} = Z \times \prod_{p \notin \Sigma} X(\QQ_p) \]
for an open and closed set $Z \subset \prod_{p \in \Sigma} X(\QQ_p)$. In particular, if $X(\QQ) \neq \varnothing$, then Skorobogatov's conjecture predicts that $X(\QQ)$ is dense in $\prod_{p \notin \Sigma} X(\QQ_p)$, and \emph{a fortiori} in $X(\QQ_p)$ for almost all \hbox{primes $p$}. Density questions of this kind were studied at $p=2$ by Swinnerton-Dyer, who showed in \cite[Theorem 5]{SwinnertonDyer2013} that for the surfaces $V_c\colon X_0^4+cX_1^4=X_2^4+cX_3^4$ the set $V_c(\QQ)$ is dense in $V_c(\QQ_2)$ when $c\in\{2,4,8\}$. The $p$-adic density of rational points on split Kummer surfaces was studied by Pannekoek. He proved in \cite[Theorem 3.4]{Pannekoek2013} that, for the elliptic curve $E:y^2=x^3+x$, $\Kum(E\times E)(\QQ)$ is dense in $\Kum(E\times E)(\QQ_p)$ for every prime $p>7$ satisfying $p\equiv3\pmod{4}$. In \cite[Theorem 3.3]{Pannekoek2013}, he also gave an explicit elliptic curve $E/\QQ$ and a set $R$ of 331 primes for which $\Kum(E\times E)(\QQ)$ is dense in $\prod_{p\in R}\Kum(E\times E)(\QQ_p)$.

In contrast, Theorem~\ref{thm:main} gives $p$-adic density at all but finitely many primes $p$ for infinitely many Kummer surfaces, while Theorem~\ref{thm:simultaneous} extends this example of an elliptic curve and a set of $331$ primes to infinite sets for generic elliptic curves. Our results thus provide new evidence for the conjecture on a broad scale.

\begin{remark}\label{rem:Valloni}
    Valloni has studied analogous density questions for supersingular K3 surfaces over global function fields, finding strikingly different conclusions. For $k$ such a field of characteristic $p>0$ and $X/k$ a supersingular K3 surface of Artin invariant $a$, he showed that, if $X$ descends to $k^{p^a}$ and $X(k)\ne\varnothing$, then there is no place $v$ at which $X(k)$ is dense in $X(k_v)$ \cite[Theorem 1.2(1)]{Valloni2024}. Valloni also constructed a constant supersingular K3 surface over every global function field of characteristic two whose rational points are not dense in the Brauer--Manin set \cite[Theorem~1.1]{Valloni2026}. 
\end{remark}

\subsection{Method of proof}\label{subsec:method}

We build on the work of Pannekoek mentioned above, and in particular on the following criterion, which reduces the task of demonstrating $p$-adic density of rational points on a split Kummer surface to that of the rational points on certain quadratic twists $E_D$ of $E$.

\begin{theorem}[{\cite[Theorem 3.20]{Pannekoek2013}}]\label{thm:Pannekoek}
    Let $S$ be a finite set of primes. Suppose that, for every $(d_p)_{p\in S}\in\prod_{p\in S}\QQ_p^\times$, there exists $D\in\QQ^\times$ such that $d_p/D\in\QQ_p^{\times 2}$ for every $p\in S$ and $E_D(\QQ)$ is dense in $\prod_{p\in S}E_D(\QQ_p)$. Then $\Kum(E\times E)(\QQ)$ is dense in $\prod_{p\in S}\Kum(E\times E)(\QQ_p)$.
\end{theorem}

In the case $S=\{p\}$, where $p$ is an odd prime of good reduction, the criterion asks whether there exist twists $D\in\QQ$ lying in each of the four classes of $\QQ_p^\times/\QQ_p^{\times2}$ such that $E_D(\QQ)$ is dense in $E_D(\QQ_p)$. The two ramified classes are easier to handle, being dealt with by a variant of an argument of Pannekoek (see Proposition~\ref{prop:ramified-twists}), while the bulk of this paper is dedicated to dealing with the tricky case of unramified classes. Here, writing $d$ for the reduction of $D$ modulo $p$, we have $E_D(\QQ_p)\cong\ZZ_p\times E_d(\FF_p)$ whenever $p\ne\#E_d(\FF_p)$. Since $E_d(\FF_p)$ need not be cyclic, $E_D(\QQ_p)$ may require two topological generators.

To approximate a pair of generators by rational points on a quadratic twist, we extend an idea present in \cite[Chapter 4]{Pannekoek2013} by considering hyperelliptic curves $C\colon w^2=g(t)$ equipped with two independent maps to $E$. Each $t\in\QQ$ with $g(t)\ne0$ then gives the rational point $(t,1)$ on the quadratic twist $C_D\colon Dw^2=g(t)$ with $D=g(t)$, and hence two rational points on $E_D$. In particular, we will work with curves satisfying the following hypotheses.

\begin{enumerate}
    \item[(H0)] The curve $C/\QQ$ is a hyperelliptic curve of genus $g_C\ge2$ given by an equation $w^2=g(t)$, where $g(t)\in\ZZ[t]$ is square-free of degree $2g_C+1$ or $2g_C+2$.
    \item[(H1)] There are two non-constant morphisms $\phi_1,\phi_2\colon C\to E$ defined over $\QQ$ satisfying
    \begin{equation*}
        \phi_i\circ\iota=[-1]\circ\phi_i,\qquad i=1,2,
    \end{equation*}
    where $\iota$ denotes the hyperelliptic involution of $C$.
    \item[(H2)] Given a prime $p$, write $C$, $E$ and $\phi_i$ also for the corresponding reductions over $\FF_p$. For every sufficiently large prime $p$ of good reduction for the models above, the induced homomorphism over $\FF_p$
    \begin{equation*}
        v=(\phi_{1,*},\phi_{2,*})\colon\Jac(C)\to E^2
    \end{equation*}
    is surjective.
    \item[(H3)] For every sufficiently large prime $p$, the kernel of $v$ is geometrically connected.
\end{enumerate}

Under these hypotheses we prove the following.

\begin{theorem}[= Theorem \ref{thm:conditional_construction_body}]\label{thm:conditional_construction}
    Let $E/\QQ$ be a non-CM elliptic curve and suppose that there exists a curve $C$ satisfying hypotheses \emph{(H0)}--\emph{(H3)}. Then $\Kum(E\times E)(\QQ)$ is dense in $\Kum(E\times E)(\QQ_p)$ for all sufficiently large primes $p$.
\end{theorem}

The main step in the proof of Theorem~\ref{thm:conditional_construction} is to solve the \emph{finite-field generation problem}: for a prime $p$ and choice of $d\in\FF_p^\times$, is there a point $c=(t,w)\in C_d(\FF_p)$ for which $\phi_1(c)$ and $\phi_2(c)$ generate $E_d(\FF_p)$? By estimating the number of points $c$ for which $\phi_1(c)$ and $\phi_2(c)$ generate $E_d(\FF_p)/\ell E_d(\FF_p)$ for each prime $\ell$ dividing $\#E_d(\FF_p)$, we show that the answer is positive for every sufficiently large $p$ and every $d$ with $p\ne\#E_d(\FF_p)$. To do so, we must distinguish between the primes $\ell$ for which this quotient is one-dimensional and those for which it is two-dimensional, with the latter case being more delicate. The case of the largest prime for which this quotient is two-dimensional brings particular difficulty; to avoid this we turn to a bound due to Schoof, which requires the non-CM hypothesis (see Remark~\ref{rem:schoof's_estimate_fails_CM}).

To pass from finite-field generation to the full $p$-adic density statement when $p\ne\#E_d(\FF_p)$, we take $D=g(s)$ for an integer $s$ lifting $t$. Ensuring that $E_D(\QQ)$ is dense in $E_D(\QQ_p)$ then boils down to making a suitable choice of $s$ modulo $p^2$ (see Proposition~\ref{prop:lifting-unram-twists}). The case $p=\#E_d(\FF_p)$ is instead handled by Proposition~\ref{prop:density-swap}.

To deduce Theorem~\ref{thm:main}, it remains to exhibit a suitable curve $C$. For every non-CM curve $E$, a construction of Mestre (see \cite[Theorem 3]{Mestre1992}) provides a curve $C$ of genus $6$ with two maps to $E$, and we verify in \S\ref{subsec:mestre-construction} that it satisfies \textup{(H0)}--\textup{(H3)}. Theorem~\ref{thm:conditional_construction} thus applies to every non-CM curve $E$, giving Theorem~\ref{thm:main}.

The simultaneous approximation at arbitrarily many primes required for Theorem~\ref{thm:simultaneous} needs more. Indeed, if the orders of the groups $E_d(\FF_p)$ at different primes share prime factors, then two points generating each factor need not generate the product. To avoid this issue, we use Serre's open image theorem and the Chebotarev density theorem to construct $S$ so that the orders of each $E_d(\FF_p)$ for $p\in S$ are pairwise coprime away from a fixed finite set of primes $\Lambda_E$. For $\ell\in\Lambda_E$, we prescribe the $\ell$-primary components of the reductions of our two points exactly. To make this work, we must use a refinement of Pannekoek's criterion which allows the twist $D$ to depend on the points being approximated (see Proposition~\ref{prop:Pannekoek_reduction}). We then conclude by using the Chinese remainder theorem to combine several local choices.

For the CM curve $E\colon y^2=x^3-x$ of Theorem~\ref{thm:cm_example}, we argue again via Theorem~\ref{thm:Pannekoek} and the finite-field generation problem, although we must modify the argument. Indeed, Schoof's bound is not available for $E$ and so we instead use the construction of Rubin and Silverberg of a hyperelliptic curve $C$ with \emph{three}, rather than two, independent maps to $E$ (see \cite[Theorem~4.5]{RubinSilverberg2001}). The avoidance of Schoof's bound further allows us to establish reasonably-sized lower bounds for $p$, treating every prime $p\ge10^{10}$ and leaving the remaining primes to be checked computationally. Note that, for the non-CM case, the very slowly decaying error term in Schoof's bound would make any explicit threshold for $p$ prohibitively large.
 
Finally, the proof of Theorem~\ref{thm:conditional_construction} also shows the existence of many twists $D$ for which $E_D(\QQ)$ is dense in $E_D(\QQ_p)$. In the setting of Mestre's construction, where $g(t)$ has degree $14$, Stewart and Top show that $E/\QQ$ has $\gg T^{1/7}/(\log T)^2$ square-free twists $D$ with $|D|<T$ and $\rank{}E_D(\QQ)\ge2$ (see \cite[Theorem 3]{StewartTop1995}). As the twists supplied by Proposition~\ref{prop:lifting-unram-twists} are cut out from this family by a congruence condition on $s$ modulo $p^2$, we obtain the following refinement.
 
\begin{theorem}[= Corollary \ref{cor:counting_dense_twists}]\label{thm:counting_dense_twists}
    Let $E/\QQ$ be a non-CM elliptic curve. For every sufficiently large prime $p$, we have
    \begin{equation*}
        \#\left\{
        D\in\ZZ:
        \begin{array}{l}
        D\text{ is square-free},\quad 0<|D|<T,\\
        \rank{}E_D(\QQ)\ge2,\\
        E_D(\QQ)\text{ is dense in }E_D(\QQ_p)
        \end{array}
        \right\}
        \gg_{E,p}\frac{T^{1/7}}{(\log T)^2}.
    \end{equation*}
\end{theorem}
 
\begin{remark}
    Similar results hold for other families considered in \cite{StewartTop1995}. For example, one can check that the hypotheses (H0)--(H3) also hold for the family of Theorem 4 therein. This consists of curves $E\colon y^2=x^3+Ax+B$ with $-A=\alpha^2+\alpha\gamma+\gamma^2$ for some $\alpha,\gamma\in\QQ$, not both zero. After a suitable reparameterisation, the corresponding polynomial $g(t)$ has degree $8$, and the proof of Theorem~\ref{thm:counting_dense_twists}, with \cite[Theorem 1]{StewartTop1995} in place of \cite[Theorem 2]{StewartTop1995}, improves the lower bound to $\gg_{E,p}T^{1/4}$ for such a curve.
\end{remark}

\begin{remark}
    Returning to the setting of global function fields, we note that the strategy for solving the finite-field generation problem should go through therein. However, the lifting argument used to establish $p$-adic density of rational points on Kummer surfaces cannot carry over to this setting because, if $k$ is such a field, then $E^{1}(k_v)$ is never topologically finitely generated. This observation explains the stark difference between our results and those discussed in Remark~\ref{rem:Valloni}.
\end{remark}

\subsection{Outline of the paper}

Section~\ref{sec:kummer_to_twists} reduces the density statement on Kummer surfaces to finding quadratic twists $E_D$ for which $E_D(\QQ)$ is dense in $E_D(\QQ_p)$ and treats the ramified twists. Section~\ref{sec:finite_field_generation} reduces the problem of proving Theorem~\ref{thm:conditional_construction} to that of finding, for the unramified twists $d$ with $p\ne \#E_d(\FF_p)$, points $c\in C_d(\FF_p)$ whose images $\phi_1(c)$ and $\phi_2(c)$ generate $E_d(\FF_p)$.

Sections~\ref{sec:spanning_conditions} and~\ref{sec:simultaneous_spanning} use covers of $C_d$ to count points whose two images generate the quotients $E_d(\FF_p)/\ell E_d(\FF_p)$, for primes $\ell$ dividing the order of the group $E_d(\FF_p)$. Section~\ref{sec:solving_finite_field_generation} combines these counts to find points whose images generate the whole group. Appendix~\ref{sec:abelian_covers} gives the facts about covers and Frobenius used in the counting arguments.

Section~\ref{sec:mestre} proves Theorem~\ref{thm:conditional_construction} and then applies Mestre's construction to deduce each of Theorems~\ref{thm:main}, \ref{thm:simultaneous} and \ref{thm:counting_dense_twists}.

Section~\ref{sec:CM} uses Rubin and Silverberg's construction, along with explicit error bounds, to prove Theorem~\ref{thm:cm_example}. The proof is finished by an explicit computational check.

\subsection{Acknowledgements} 
We thank Margherita Pagano for her helpful input in the early stages of this work, and Asimina S.~Hamakiotes for many useful discussions. We thank David Angdinata for helpful conversations regarding Lean conventions and autoformalisation. We also thank Alexei Skorobogatov for comments on a first draft and bringing the work of Valloni to our attention.

Part of this work was carried out while the first-named author was supported by the scientific programme ``Enhancing the Research Capacity in Mathematical Sciences (PIKOM)'', No.~DO1-67/05.05.2022, of the Ministry of Education and Science of Bulgaria. The first-named author also thanks the Max Planck Institute for Mathematics in Bonn for its hospitality, financial support and excellent working conditions.

Initially, the second- and third-named authors were supported by the Engineering and Physical Sciences Research Council [EP/S021590/1], the EPSRC Centre for Doctoral Training in Geometry and
Number Theory (The London School of Geometry and Number Theory), University
College, London. The second-named author was also supported by the National Science Foundation under Grant No.~DMS-2424556 while in residence at the Institute for Computational and Experimental Research in Mathematics in Providence, RI, during the Computations on K3 Surfaces and Related Varieties semester program. The third-named author is now supported by an EPSRC Postdoctoral Pathway Prize Fellowship [EP/Z534948/1].

\subsection{AI declaration}\label{subsec:CHATGPT}
OpenAI's GPT-5.6 assisted with literature searches and helped prove some of the technical results regarding geometric connectedness, in particular Lemma \ref{lem:auxiliary_pullback_geometrically_connected}. GPT-5.6 and later GPT-6 also helped with computational checks for the curve $E\colon y^2=x^3-x$, testing the validity of Theorem~\ref{thm:cm_example} at small primes. GPT-6 further aided with tightening the bounds needed in \S\ref{subsec:CM_effective} to finish the proof of that theorem. After the completion of an early draft, both GPT-6 and Anthropic's Opus 5.5 were used to review the manuscript. They each suggested various edits, including simplifications of intermediate technical results, some of which have been incorporated into this final version. Notably, Opus 5.5 suggested the removal from Theorem~\ref{thm:simultaneous} of the assumption that $E$ be a Serre curve. Finally, GPT-6.3 suggested the proof of Proposition~\ref{prop:density-swap}.

\subsection{Lean formalisation}
After completion of this work, a draft was passed into Google Antigravity, through which Gemini 4 Carbon and Neon autonomously formalised the results in Lean (see \cite{KummerLean}) over four days. Only the finite small prime check implemented in Magma as part of the proof of Theorem~\ref{thm:cm_example} is taken as an additional axiom.  While much background was drawn from both MathLib and TauCeti, several classical results were formalised along the way.

We caution that, although we have checked that the arguments generally line up, we cannot guarantee that the formal proofs match exactly the natural language proofs herein. 

\subsection{Notation and conventions}\label{subsec:notation}
The following notation is used throughout.

\begingroup
\small
\renewcommand{\arraystretch}{1.05}

\begin{longtable}{@{}p{0.27\textwidth}p{0.67\textwidth}@{}}
\toprule
\textbf{Notation} & \textbf{Meaning}\\
\midrule
\endfirsthead
\toprule
\textbf{Notation} & \textbf{Meaning}\\
\midrule
\endhead
\bottomrule
\endfoot

\multicolumn{2}{@{}l}{\emph{Quadratic twists and the hyperelliptic curve}}\\[2pt]
\multicolumn{2}{@{}p{0.94\textwidth}@{}}{
Here $E/\QQ$ is an elliptic curve defined over $\QQ$, and $C\colon w^2=g(t)$ is a curve satisfying \emph{(H0)}--\emph{(H2)} as fixed in \S\ref{sec:finite_field_generation}.
}\\[4pt]
$E_D$ & The quadratic twist of $E/\QQ$ by $D \in \QQ^{\times}$.\\
$C_D$ & The quadratic twist $Dw^2=g(t)$ of $C$, a hyperelliptic curve of genus $g_C$.\\
$\phi_1,\phi_2$ & The two morphisms $C_d\to E_d$ of
Lemma~\ref{lem:twisted_morphisms}.\\[4pt]

\midrule
\multicolumn{2}{@{}l}{\emph{Points over finite fields}}\\[2pt]
\multicolumn{2}{@{}p{0.94\textwidth}@{}}{
Here $p$ is a prime at which $E$ and $C$ have good reduction, sufficiently large that the conclusion of \emph{(H2)} holds. For $d\in\FF_p^\times$, we reuse $E_d$, $C_d$ and $\phi_i$ for the corresponding twists and morphisms over $\FF_p$.}\\[4pt]

$G$ & The finite abelian group $E_d(\FF_p)$.\\

$\ell$, $V_\ell$ & A prime $\ell$ dividing $\#G$ and the quotient $V_\ell=G/\ell G$.\\

$G_\Lambda$, $\pr_\Lambda$
& The $\Lambda$-primary part of $G$, for a finite set of primes $\Lambda$, and the projection onto it.\\

$P_i(c)$ & The point $\phi_i(c)\in E_d(\FF_p)$, where
$c\in C_d(\FF_p)$, for $i=1,2$; see \eqref{eq:points}.\\

$\Pc_1$, $\Pc_2$ & The sets of primes $\ell\mid\#G$ for which
$\dim_{\FF_\ell}V_\ell=1$ and $2$, respectively.\\

$r$, $q$ & Primes in $\Pc_1$ and $\Pc_2$, respectively.\\

$\A$, $c_t$ & The set $\A=\{t\in\FF_p:g(t)\in d\FF_p^{\times2}\}$, with a fixed point $c_t=(t,w_t)\in C_d(\FF_p)$ for each $t\in\A$; see Notation~\ref{not:sieve_sets}(iii).\\

$\A_\ell$ & The set of $t\in\A$ for which the images of
$P_1(c_t)$ and $P_2(c_t)$ span $V_\ell$; see Notation~\ref{not:sieve_sets}(iv).\\

$\A_n$ & The intersection $\bigcap_{\ell\mid n}\A_\ell$, where $n$ is a positive square-free divisor of $\#G$; see Notation~\ref{not:sieve_sets}(v).\\[4pt]

\midrule
\multicolumn{2}{@{}l}{\emph{Galois covers over $\FF_p$ and Frobenius}}\\[2pt]
\multicolumn{2}{@{}p{0.94\textwidth}@{}}{
Here $\Phi=(\phi_1,\phi_2)\colon C_d\to E_d^2$, so that $\Phi(c)=(P_1(c),P_2(c))$. The general notation for covers of curves is introduced in \S\ref{sec:abelian_covers}, and the curves $X^R_U$ are introduced in \S\ref{subsec:abelian_cover}.}\\[4pt]
$\Gamma_\rho$
& Galois group of an abelian Galois cover $\rho\colon X\to C$.\\
$\pi_X$
& Frobenius endomorphism of $X/\FF_p$.\\
$\Fr_c^X$
& Frobenius element in $\Gamma_\rho$ above $c\in C(\FF_p)$ (see Definition~\ref{def:Frobenius_element}).\\
$X/H$
& Quotient cover associated with a subgroup $H\le\Gamma_\rho$.\\
$\Lc$
& The isogeny $\pi_{E_d}-1\colon E_d\to E_d$, whose kernel is $G$.\\
$X^R_U\to C_d$
& Pullback along $\Phi-R$ of the isogeny $\Lc_U\times\Lc_U$ induced by $\Lc$, where $U\le G$ and $R\in G^2$; see Lemma~\ref{lem:abelian_cover}.\\
$\C^R_n$
& Points $c\in C_d(\FF_p)$ with $\pr_\Lambda(\Phi(c))=R$ spanning $V_\ell$ for every $\ell\mid n$; see Notation~\ref{not:congruence_sets}.\\ [4pt]

\midrule
\multicolumn{2}{@{}l}{\emph{Elliptic curves over $\QQ_p$}}\\[2pt]
\multicolumn{2}{@{}p{0.94\textwidth}@{}}{
Here $E/\QQ_p$ is an elliptic curve defined over $\QQ_p$. For $d\in\QQ_p^\times$, we reuse $E_d$ for the corresponding twist.
}\\[4pt]
$\red_p$ & The reduction map $E(\QQ_p)\to E(\FF_p)$. \\
$E^0(\QQ_p)$ &  The points of $E(\QQ_p)$ with smooth image under $\red_p$. \\
$E^1(\QQ_p)$ &  The points of $E(\QQ_p)$ with image the identity under $\red_p$. \\[4pt]

\end{longtable}

\endgroup

\noindent \textbf{Asymptotic notation.} We use the standard notation $F=O(H)$, $F\ll H$ and $F\gg H$ with their usual meanings, as $p\to\infty$ through prime values. Unless otherwise indicated, all implied constants are independent of $p$, $E$, $d$ and the chosen sets of primes. A subscript indicates permitted dependence; for example, $\ll_E$ allows the constant to depend on $E$ (and on the fixed curve $C$ and morphisms $\phi_1,\phi_2$), but not on $p$ or $d$.

\section{From Kummer surfaces to quadratic twists}\label{sec:kummer_to_twists}

Let $E/\QQ$ be the elliptic curve $y^2=f(x)$ and, for $D\in\QQ^\times$, let $E_D\colon\ Dy^2=f(x)$ denote the quadratic twist of $E$ by $D$. We first prove a stronger version of Theorem~\ref{thm:Pannekoek}, in which the twist $D$ is allowed to depend on the points being approximated, as well as on the classes $(d_p)_{p\in S}$.

\begin{proposition}\label{prop:Pannekoek_reduction}
    Let $S$ be a finite set of primes. Suppose that, for every $(d_p)_{p\in S}\in\prod_{p\in S}\QQ_p^\times$ with $v_p(d_p)\in\{0,1\}$ and $(T_p,U_p)_{p\in S}\in\prod_{p\in S}E_{d_p}(\QQ_p)^2$, there exists $D\in\QQ^\times$ such that, for every $p\in S$ we have $d_p/D\in\QQ_p^{\times 2}$ and that $(T_p,U_p)_{p\in S}$ lies in the closure of
    \[ \bigl\{(\psi_p(P),\psi_p(Q))_{p\in S}: P,Q\in E_D(\QQ)\bigr\}\subseteq\prod_{p\in S}E_{d_p}(\QQ_p)^2, \]
    where $\psi_p\colon E_D\to E_{d_p}$ denotes the $\QQ_p$-isomorphism $(x,y)\mapsto(x,\sqrt{D/d_p}\cdot y)$ for some choice of square root. Then $\Kum(E\times E)(\QQ)$ is dense in $\prod_{p\in S}\Kum(E\times E)(\QQ_p)$.
\end{proposition}

\begin{proof}
    We apply the argument of \cite[Theorem 3.20]{Pannekoek2013} to each point in turn. Write $X=\Kum(E\times E)$ and let $Y\subseteq X$ be the open subset given by $z^2=f(x_1)f(x_2)$ with $z\ne 0$. Also write $A_d=(E_d\setminus E_d[2])^2$ and let $q_d\colon A_d\to Y$ be the quotient map sending $((x_1,y_1),(x_2,y_2))$ to $(x_1,x_2,dy_1y_2)$. As $X$ is smooth and geometrically integral, $Y(\QQ_p)$ is dense in $X(\QQ_p)$ for every $p$. Therefore, it suffices to approximate an arbitrary point $R=(R_p)_{p\in S}\in\prod_{p\in S}Y(\QQ_p)$.

    By \cite[Lemma 3.16]{Pannekoek2013}, for each $p\in S$ we may choose $d_p\in\QQ_p^\times$ and $(T_p,U_p)\in A_{d_p}(\QQ_p)$ such that $q_{d_p}(T_p,U_p)=R_p$. Replacing $d_p$ by $d_p\lambda^2$ and $(T_p,U_p)$ by its image under $(x,y)\mapsto(x,\lambda^{-1}y)$ for suitable $\lambda\in\QQ_p^\times$, we may assume that $v_p(d_p)\in\{0,1\}$. Take $D$ and $\psi_p$ as in the statement, so that $q_{d_p}\circ(\psi_p\times\psi_p)=q_D$ on $A_D$ over $\QQ_p$. Also by hypothesis, we can choose $P,Q\in E_D(\QQ)$ so that $(\psi_p(P),\psi_p(Q))_{p\in S}$ is arbitrarily close to $(T_p,U_p)_{p\in S}$. The pair $(T_p,U_p)$ lies in the open subset $A_{d_p}(\QQ_p)$, so sufficiently good approximations satisfy $(P,Q)\in A_D(\QQ)$. Continuity of the quotient maps then shows that $q_D(P,Q)\in Y(\QQ)$ can be taken to be arbitrarily close to $R$ at every prime in $S$, proving the required density.
\end{proof}

For the most part we shall restrict our attention to odd primes $p$ and focus on the case $S=\{p\}$ of Theorem~\ref{thm:Pannekoek}, which follows from the above. In this case, if $u\in\ZZ_p^\times$ is a non-square unit, then the four elements of $\QQ_p^\times/\QQ_p^{\times 2}$ are represented by $1$, $u$, $p$ and $up$, so Proposition~\ref{prop:Pannekoek_reduction} reduces the problem of proving Theorem~\ref{thm:conditional_construction} to that of constructing suitable global twists for these four local classes. The classes represented by $1$ and $u$ are unramified, while those represented by $p$ and $up$ are ramified.

We will return to the full statement of Proposition~\ref{prop:Pannekoek_reduction} only in the proof of Theorem~\ref{thm:simultaneous}, when combining these constructions with the Chinese remainder theorem.

\subsection{Ramified twists}
We first turn our attention to the ramified classes of $\QQ_p^\times/\QQ_p^{\times2}$. The following lemmata show that the $\QQ_p$-points on the corresponding quadratic twists of an elliptic curve $E$ have a particularly simple structure. Throughout, we fix a prime $p>7$.

\begin{lemma}\label{lem:additive-E0}
    Let $E/\QQ_p$ be an elliptic curve of additive reduction. Then there is an isomorphism of topological groups
    \[ E^0(\QQ_p) \cong \ZZ_p. \]
\end{lemma}

\begin{proof}
    This is a special case of \cite[Theorem 1.1]{Pannekoek2013}; note that the restriction $p>7$ is necessary.
\end{proof}

This description, combined with an analysis of reduction types of ramified twists of elliptic curves with good reduction, gives the following structure result.

\begin{lemma}\label{lem:ramified-twist-decomp}
    Let $u\in \ZZ_p^\times$ be a non-square unit and set $d=p$ or $d=up$. Let $E/\QQ_p$ be an elliptic curve with good reduction. We have an isomorphism of topological groups
    \[ E_d(\QQ_p) \cong \ZZ_p \times E_d(\QQ_p)[2]. \]
\end{lemma}

\begin{proof}
    Because $E$ has good reduction, the twist $E_d$ has additive, potentially good reduction. Moreover, $E_d$ has Kodaira type I$_0^*$ by \cite[Table 4]{BRSTTW2025}. Likewise consulting the table on \cite[p.~365]{SilvermanAdvanced}, we see that the geometric component group $E_d(\QQ^\mathrm{nr}_p)/E^0_d(\QQ^\mathrm{nr}_p)$ is therefore isomorphic to $C_2\times C_2$. In particular, $E_d(\QQ_p)/E^0_d(\QQ_p)$ is killed by multiplication-by-$2$.

    By Lemma~\ref{lem:additive-E0}, we have $E_d^0(\QQ_p)\cong \ZZ_p$ and so multiplication-by-$2$ is an automorphism of $E_d^0$. Given $P\in E_d(\QQ_p)$, we have $2P\in E_d^0(\QQ_p)$ and so there is a unique $Q\in E_d^0(\QQ_p)$ such that $2Q=2P$. The difference $P-Q$ lies in $E_d(\QQ_p)[2]$ and is unique. This shows that the addition map
    \[ E_d^0(\QQ_p)\times E_d(\QQ_p)[2] \longrightarrow E_d(\QQ_p) \]
    is a continuous bijection, with the conclusion following because, again, $E_d^0(\QQ_p)\cong \ZZ_p$.
\end{proof}

We now adapt the proof of \cite[Proposition~3.27]{Pannekoek2013} to exploit this structure. First, recall that a topological group is \emph{procyclic} if it is profinite and contains a dense cyclic subgroup.

\begin{lemma}\label{lem:procyclic-twists}
    Fix $d\in\QQ_p^\times$ and let $E/\QQ$ be an elliptic curve given by a fixed Weierstrass equation $y^2=f(x)$ and with a fixed infinite procyclic subgroup $Z\le E_d(\QQ_p)$. There exists $D\in\QQ^\times$ such that $d/D \in \QQ_p^{\times 2}$ and a subgroup $Y\le E_D(\QQ)$ such that the image of $Y$ under $(x,y)\mapsto (x,y\cdot \sqrt{D/d})$ in $E_d(\QQ_p)$ is dense in $Z$.
\end{lemma}

\begin{proof}
    We first show that points in $E_d(\QQ_p)$ sufficiently close to a topological generator $P\in Z$ also generate $Z$ topologically. Indeed, because $E^1_d(\QQ_p)$ has finite index in $E_d(\QQ_p)$, we have that $U=Z\cap E_d^1(\QQ_p)$ is an infinite closed subgroup of $E_d^1(\QQ_p)\cong \ZZ_p$. Therefore, $U$ is open and also isomorphic to $\ZZ_p$. It also follows that $U$ is open in $E_d(\QQ_p)$, hence so is $P+pU$. Write $m=[Z\colon U]$, so that $mP$ topologically generates $U$. For any $Q\in P+pU$, we have $mQ\equiv mP\pmod{pU}$, so $mQ$ topologically generates $U$ and, moreover, $Q$ generates $Z/U$.

    Now write $P=(s,t)\in Z$ for a topological generator and choose $(u,v)\in\QQ^2$ arbitrarily $p$-adically close to $(s,t)$. Note that $t\ne0$ because $P$ has infinite order. We have that $D=f(u)/v^2$ is arbitrarily close to $f(s)/t^2=d$, so $D/d\in\QQ_p^{\times2}$ is arbitrarily close to $1$ and a choice of $\sqrt{D/d}$ is also arbitrarily close to $1$. Therefore, the image of $(u,v)$ in $E_d(\QQ_p)$ is arbitrarily close to $P\in Z$ and so must also be a topological generator. We take $Y=\langle(u,v)\rangle$.
\end{proof}

Lemma~\ref{lem:procyclic-twists} now allows us to construct suitable twists for curves with non-trivial rational $2$-torsion in the ramified case. We do so by exploiting the fact that $E_d(\QQ_p)$ modulo the image of $E(\QQ)[2]$ is procyclic in this instance.

\begin{proposition}\label{prop:ramified-twists}
    Let $u\in \ZZ_p^\times$ be a non-square unit and set $d=p$ or $d=up$. Let $E/\QQ\colon y^2 = x^3+ax+b$ be a minimal model for an elliptic curve with good reduction at $p$. Further assume that either $E(\QQ)[2]\ne \{\Oc\}$ or $ab\in\ZZ_p^\times$. There exists $D\in\QQ^\times$ such that $d/D\in\QQ_p^{\times 2}$ and $E_D(\QQ)$ is dense in $E_D(\QQ_p)$.
\end{proposition}

\begin{proof}
    If either $E$ has full rational $2$-torsion or $E(\QQ)[2]=E(\QQ_p)[2]=\langle P\rangle$, then we apply Lemma~\ref{lem:procyclic-twists} to $E_d^0(\QQ_p)\cong \ZZ_p$ and conclude by Lemma~\ref{lem:ramified-twist-decomp}, using that quadratic twisting preserves $2$-torsion. If $E(\QQ)[2]=\langle P\rangle$ and there exists $Q\in E(\QQ_p)[2]$ such that $E(\QQ_p)[2]\cong \langle P\rangle \times \langle Q\rangle$, then we may instead use the procyclic subgroup $E_d^0(\QQ_p)\times \langle Q\rangle$.

    Finally, the case $ab\in\ZZ_p^\times$ is handled by \cite[Proposition 4.33]{Pannekoek2013}.
\end{proof}

This fully resolves the ramified cases required for Theorem~\ref{thm:conditional_construction}.

\subsection{Unramified twists}\label{subsec:unramified_twists}

To emulate Proposition~\ref{prop:ramified-twists} for the unramified classes, we need to account for the fact that $E_d(\QQ_p)$ may need two independent generators, neither of which being preserved under quadratic twist.

Given an elliptic curve $E/\QQ$ with good reduction at $p$, every twist by a $p$-adic unit has good reduction. Let $D$ be an element of $\ZZ_p^\times$ and let $\overline{D}\in\FF_p^\times$ be its reduction. In this setting, we have an exact sequence
\begin{equation}\label{eq:reduction-exact-sequence}
    0\longrightarrow E_D^1(\QQ_p)\longrightarrow E_D(\QQ_p) \xrightarrow{\ \red_p\ } E_{\overline{D}}(\FF_p)\longrightarrow 0.
\end{equation}
In the case that $p\nmid\#E_{\overline{D}}(\FF_p)$ (equivalently, $p\ne\#E_{\overline{D}}(\FF_p)$ by the Hasse bound), we see that this exact sequence splits by mirroring the proof of Lemma~\ref{lem:ramified-twist-decomp}.

\begin{lemma}\label{lem:unramified-twist-splitting}
    Fix $D\in\ZZ_p^\times$ and suppose that $p\nmid\#E_{\overline{D}}(\FF_p)$. There is an isomorphism of topological groups
    \[ E_D(\QQ_p)\cong \ZZ_p\times E_{\overline{D}}(\FF_p). \]
\end{lemma}

\begin{proof}
    Write $N=\#E_{\overline{D}}(\FF_p)$. Since $p$ is odd, we have $E_D^1(\QQ_p)\cong\ZZ_p$ by \cite[Proposition VII.2.2 and Theorem IV.6.4]{Silverman2009}. As $p\nmid N$, multiplication-by-$N$ is an automorphism of $E_D^1(\QQ_p)$. Given $P\in E_D(\QQ_p)$, we have $NP\in E_D^1(\QQ_p)$ by \eqref{eq:reduction-exact-sequence}, and so there is a unique $Q\in E_D^1(\QQ_p)$ such that $NQ=NP$. The difference $P-Q$ lies in $E_D(\QQ_p)[N]$ and is unique, so the addition map
    \[ E_D^1(\QQ_p)\times E_D(\QQ_p)[N]\longrightarrow E_D(\QQ_p) \]
    is a continuous bijection. In particular, $\red_p$ restricts to an isomorphism $E_D(\QQ_p)[N]\to E_{\overline{D}}(\FF_p)$.
\end{proof}

As such, much of this article is devoted to finding a twist $D\in \QQ^\times$ and points of $E_D(\QQ)$ whose reductions generate $E_{\overline{D}}(\FF_p)$. The $\ZZ_p$-part will then be handled by Proposition~\ref{prop:lifting-unram-twists} when $p\ne\#E_{\overline D}(\FF_p)$. The remaining case is treated separately in Proposition~3.5. Note that, when $E_{\overline{D}}(\FF_p)$ is cyclic of order prime to $p$, we are immediately done by Lemma~\ref{lem:procyclic-twists}.

\section{Reduction to finite-field generation}\label{sec:finite_field_generation}

From hereon, we fix an elliptic curve $E/\QQ\colon y^2=x^3+ax+b$ with $a,b\in\ZZ$ and a curve $C/\QQ$ satisfying hypotheses (H0)--(H2) of \S\ref{subsec:method}. In particular, recall that we use $\iota$ to denote the hyperelliptic involution of $C$, while $v=(\phi_{1,*},\phi_{2,*})\colon\Jac(C)\to E^2$ is the induced homomorphism over $\FF_p$ for each prime $p$ as in (H2). Note that we do not assume (H3) throughout the following sections, instead indicating its consequences in the statements of relevant results.

We now fix a prime $p>7$ of good reduction for the models of $E$ and $C$ above, sufficiently large so that the conclusion of (H2) holds.

Let $K$ be one of $\QQ$, $\QQ_p$ or $\FF_p$. For $d\in K^\times$, we write $C_d\colon dw^2=g(t)$ for the quadratic twist of $C$ by $d$, so that $C_1=C$. The hypotheses above also give covers $C_d \to E_d$:

\begin{lemma}\label{lem:twisted_morphisms}
    For $d\in K^\times$ as above, there are morphisms $\phi_1^d,\phi_2^d\colon C_d\to E_d$ defined over $K$ and with $\phi_i^1=\phi_i$ satisfying the following properties:
    \begin{enumerate}
        \item[(i)] For $i=1,2$, we have $\phi_i^d\circ\iota=[-1]\circ\phi_i^d$, and $\deg\phi_i^d=\deg\phi_i$;
        \item[(ii)] If $d'=d\lambda^2$ with $\lambda\in K^\times$, then the isomorphisms $\alpha\colon C_{d'}\to C_d$, $(t,w)\mapsto(t,\lambda w)$ and $\beta\colon E_{d'}\to E_d$, $(x,y)\mapsto(x,\lambda y)$ satisfy $\phi_i^d\circ\alpha=\beta\circ\phi_i^{d'}$ for $i=1,2$;
        \item[(iii)] If $K=\QQ$ or $\QQ_p$ and $d\in\ZZ_p^\times$, then $C_d$ and $E_d$ have good reduction at $p$ and
        \[
            \red_p\circ\phi_i^d=\phi_i^{\overline{d}}\circ\red_p^{C_d},\qquad i=1,2,
        \]
        where $\overline{d}\in\FF_p^\times$ is the reduction of $d$, and $\red_p^{C_d}$ denotes reduction at $p$ on $C_d$. Moreover, $\deg\phi_i^{\overline{d}}=\deg\phi_i^d$.
    \end{enumerate}
\end{lemma}

\begin{proof}
    Choose a square-root $\delta$ of $d$ in $\overline{K}$, writing $L=K(\delta)$. The maps $\psi_C\colon C_d\to C$, $(t,w)\mapsto(t,\delta w)$ and $\psi_E\colon E_d\to E$, $(x,y)\mapsto(x,\delta y)$ are isomorphisms over $L$. We define
    \[\phi_i^d=\psi_E^{-1}\circ\phi_i\circ\psi_C.\]
    If $L\ne K$, then $\Gal(L/K)$ is generated by the involution $\sigma$ sending $\delta$ to $-\delta$. 
    In this case, $\sigma(\psi_C)=\iota\circ\psi_C$ and $\sigma(\psi_E)=[-1]\circ\psi_E$. By (H1), we have
    \begin{equation}\label{eq:twist_morphism}
         \sigma\bigl(\psi_E^{-1}\circ\phi_i\circ\psi_C\bigr)=\psi_E^{-1}\circ[-1]\circ\phi_i\circ\iota\circ\psi_C=\psi_E^{-1}\circ\phi_i\circ\psi_C,
    \end{equation}
    so $\phi_i^d$ is defined over $K$. The same conclusion holds trivially if $L=K$. Moreover, \eqref{eq:twist_morphism} shows that replacing $\delta$ by $-\delta$ does not change $\phi_i^d$. When $d=1$ we may take $\delta=1$, in which case $L=K$ and $\psi_C,\psi_E$ are the identity, so $\phi_i^1=\phi_i$.
    
    First, (i) follows from (H1) because $\psi_C\circ\iota=\iota\circ\psi_C$ and $\psi_E\circ[-1]=[-1]\circ\psi_E$. The equality of degrees follows because degree is preserved under base-extension. For (ii), taking $\lambda\delta$ to be the square root of $d'$ replaces $\psi_C$ and $\psi_E$ by $\psi_C\circ\alpha$ and $\psi_E\circ\beta$, respectively, giving the claim.

    Finally, for (iii), we base-change to $\QQ_p$ and write $L_p=\QQ_p(\delta)$, which is a (possibly trivial) unramified extension of $\QQ_p$. The models $\C/\ZZ_p\colon dw^2=g(t)$ and $\E/\ZZ_p\colon dy^2=x^3+ax+b$ have special fibres $C_{\overline{d}}$ and $E_{\overline{d}}$, respectively, and so have good reduction. The latter is a N\'eron model, so each $\phi_i^d$ extends uniquely to a morphism $\Phi_i\colon\C\to\E$. Over $\Oc_{L_p}$, the maps $\psi_C$ and $\psi_E$ extend to isomorphisms of the models, whose special fibres undergo the same coordinate changes with $\delta$ replaced by $\overline{\delta}$. The reduction of $\phi_i^d=\psi_E^{-1}\circ\phi_i\circ\psi_C$ is therefore $\phi_i^{\overline{d}}$, as claimed.

    For the degree statement, the special fibre of $\Phi_i$ is non-constant by (H2), so $\Phi_i$ is quasi-finite and proper, hence finite. As $\C$ and $\E$ are regular of dimension $2$ and $\Phi_i$ has $0$-dimensional fibres, $\Phi_i$ is flat by miracle flatness \cite[Theorem~23.1]{Matsumura1989}. Hence $\Phi_{i,*}\Oc_{\C}$ is locally free of constant rank, showing that the special fibre of $\Phi_i$ also has degree $\deg\phi_i$. That $\deg\phi_i^{\overline{d}}=\deg\phi_i^d$ then follows from two applications of (i).
\end{proof}

\begin{notation}
    From hereon we suppress $d$ in the notation $\phi_i^d$, simply writing $\phi_i\colon C_d\to E_d$.
\end{notation}

For a point $c\in C_d(K)$, where $K$ is either $\QQ$ or $\FF_p$, we write
\begin{equation}\label{eq:points}
    P_i(c)=\phi_i(c)\in E_d(K), \qquad i=1,2.
\end{equation}

Much of this work is devoted to the study of the following problem.

\medskip \noindent\textbf{Finite-field generation problem.} Given $d\in\FF_p^\times$, is there an affine point $c=(t_0,w_0)\in C_d(\FF_p)$ with $w_0\ne0$ such that $P_1(c)$ and $P_2(c)$ generate $E_d(\FF_p)$? If such a point $c$ exists, we say it solves the finite-field generation problem for $E,d$. \medskip

Before focussing on this problem, we first explain via the following results how a solution to the finite-field generation problem gives the desired global twist.

\begin{lemma}\label{lem:globalise_generating_pair}
    Fix $d\in\FF_p^\times$ and let $d_0\in\ZZ_p^\times$ be any lift of $d$. Suppose that $c=(t_0,w_0)\in C_d(\FF_p)$ solves the corresponding finite-field generation problem. For any lift $t\in\ZZ$ of $t_0$, $D=g(t)$ satisfies $D/d_0\in\QQ_p^{\times2}$ and there exists $c'\in C_D(\QQ)$ such that, writing $\overline{D}$ for the reduction of $D$, we have
    \[ \red_p \bigl( \langle P_1(c'),P_2(c')\rangle \bigr) = E_{\overline{D}}(\FF_p). \]
\end{lemma}

\begin{proof}
    Let $t\in\ZZ$ be any lift of $t_0$, put $D=g(t)$ and set $c'=(t,1)$. Since $\overline{D}=g(t_0)=dw_0^2\ne0$, we have $D\in\ZZ_p^\times$ and $\overline{D/d_0}=w_0^2$. Hensel's lemma therefore gives $D/d_0\in\QQ_p^{\times2}$. By construction, $c'\in C_D(\QQ)$. Lemma~\ref{lem:twisted_morphisms}(iii) shows that $\red_p(P_i(c'))$ is equal to $P_i(\red_p(c'))$ for $i=1,2$.

    The maps $E_{\overline{D}}\to E_d,\ (x,y)\mapsto(x,w_0y)$ and $C_{\overline{D}}\to C_d,\ (t,w)\mapsto(t,w_0w)$ are isomorphisms over $\FF_p$. They commute with $\phi_1$ and $\phi_2$ by Lemma~\ref{lem:twisted_morphisms}(ii) and the second sends the reduction of $c'$ to $c$. Hence the reductions of $P_1(c')$ and $P_2(c')$ correspond to $P_1(c)$ and $P_2(c)$ under the first isomorphism. Since the latter generate $E_d(\FF_p)$, the former generate $E_{\overline{D}}(\FF_p)$, as required.
\end{proof}

We were free above to choose an arbitrary lift $t\in\ZZ$ of $t_0\in\FF_p$. We now show that, by choosing slightly more carefully, we can guarantee a global twist as in the assumptions of Theorem~\ref{thm:Pannekoek}, so long as $p\ne \#E_d(\FF_p)$.

\begin{proposition}\label{prop:lifting-unram-twists}
    Suppose that $d\in\FF_p^\times$ is such that $p\ne \#E_d(\FF_p)$ and there exists $\overline{c}=(t_0,w_0)\in C_d(\FF_p)$ with $w_0\ne0$ at which $\phi_1\colon C_d\to E_d$ is unramified. There exists $s_0\in\ZZ$ with $s_0\equiv t_0\pmod p$ such that, for every $s\in\ZZ$ with $s\equiv s_0\pmod{p^2}$ and any lift $d'\in\ZZ_p^\times$ of $d$, the element $D=g(s)\in\QQ^\times\cap\ZZ_p^\times$ satisfies $D/d'\in\QQ_p^{\times2}$ and the image of the point $[\#E_d(\FF_p)] P_1((s,1))$ topologically generates $E_{d'}^1(\QQ_p)$.
    
    In particular, if $\overline{c}$ solves the finite-field generation problem, then $E_D(\QQ)$ is dense in $E_D(\QQ_p)$.
\end{proposition}

\begin{proof}
    Recall that $(x,y)\in E^1(\QQ_p)\cong \ZZ_p$ is a topological generator if and only if $v_p(x/y)=1$ (see \cite[Proposition VII.2.2 and Theorem IV.6.4]{Silverman2009}). Writing $c=c(s)=(s,1)$, it therefore suffices to find $s_0$ such that every $s\equiv s_0\pmod{p^2}$ gives $\#E_d(\FF_p)\cdot P_1(c)=(x,y)$ with $v_p(x/y)=1$.

    For any lift $d'$ of $d$, the $p$-adic implicit function theorem (see \cite[Theorem 2.2.1]{Igusa2000}) guarantees the existence of a unique $p$-adic analytic function $w(t)$ on the disc $\{ t\in\ZZ_p : t\equiv t_0\pmod{p}\}$ satisfying $d'w(t)^2=g(t)$ and $w(t)\equiv w_0 \not\equiv 0 \pmod p$. For $N=\#E_d(\FF_p)$ and
    \[ F(t)=z\bigl([N]\phi_1(t,w(t))\bigr),\qquad z=-x/y, \]
    we have that $[N]\circ\phi_1$ is unramified at $\overline{c}$ because $\phi_1$ is unramified and $p\nmid N$ by the Hasse bound. For any lift $t\in\ZZ$ of $t_0$, we can expand
    \[ F(t+T)=a_0 + a_1T + a_2T^2 + \cdots \in \ZZ_p[\![T]\!], \]
    with the choice of $N$ ensuring that $a_0\equiv0\pmod{p}$, whilst $[N] \circ \phi_1$ being unramified and $z$ being a local parameter of $E_d$ at $\Oc$ ensures that $a_1$ is a unit. Substituting in $pu$ for $T$, we have
    \[ F(t+pu)\equiv p(\tfrac{a_0}{p}+a_1 u)\pmod{p^2}. \]
    It follows that $v_p(F(t+pu))=1$ unless $u\equiv -\tfrac{a_0}{a_1p} \pmod{p}$, so we may conclude by taking $s_0=t+pu$ for any $u\in\ZZ$ avoiding this class modulo $p$, since $v_p(F(s))=1$ for every $s\equiv s_0\pmod{p^2}$. Indeed, for such $s$, the construction $D=g(s)$, $c=(s,1)$ is such that the image of $[N]P_1(c)$ under the isomorphism $E_D\to E_{d'}$ given by $(x,y)\mapsto(x,w(s)y)$ has $z$-coordinate $F(s)$.
\end{proof}

To handle the case $p=\#E_d(\FF_p)$, we instead turn to the following proposition.

\begin{proposition}\label{prop:density-swap}
    Let $p$ be a sufficiently large prime, suppose $d\in\ZZ_p^\times$ is such that $p=\#E_{\overline{d}}(\FF_p)$ and take $d'\in\ZZ_p^\times$ such that $d/d'\notin\QQ_p^{\times2}$. If there exists $D'\in\QQ^\times\cap\ZZ_p^\times$ with $D'/d'\in \QQ_p^{\times2}$ and $E_{D'}(\QQ)$ dense in $E_{D'}(\QQ_p)$, then there exists $D\in\QQ^\times\cap\ZZ_p^\times$ with $D/d\in\QQ_p^{\times2}$ and $E_D(\QQ)$ dense in $E_D(\QQ_p)$.
\end{proposition}

\begin{proof}
    We assume that $E_d(\QQ_p)[p]\ne\{\Oc\}$, else $E_d(\QQ_p)$ is procyclic and we may conclude directly by Lemma~\ref{lem:procyclic-twists}. Under this assumption, the exact sequence \eqref{eq:reduction-exact-sequence} splits, giving $E_d(\QQ_p)\cong E^1_d(\QQ_p)\times E_d(\QQ_p)[p]$. It then suffices to construct the twist $D$ to give $P,Q\in E_D(\QQ)$ with $P\notin E^1_{D}(\QQ_p)$ and $P,Q$ agreeing modulo $p$ but not agreeing modulo $p^2$.

    Given points $(x_1,y_1), (x_2,y_2)\in E_{D'}(\QQ_p)$, we consider the quantities
    \[t=\frac{y_2}{y_1},\hspace{0.2cm} m=t^2\cdot\frac{f'(x_1)}{f'(x_2)},\hspace{0.2cm} \lambda = -3\cdot\frac{x_2m^2-x_1t^2}{m^3-t^2},\hspace{0.2cm} u=x_1+\lambda, \hspace{0.2cm} v= x_2+m\lambda,\]
    which, as can be seen from the polynomial identity
    \[ f(x_2+mZ)-t^2f(x_1+Z)=Z^2(3(x_2m^2-t^2x_1)+(m^3-t^2)Z), \]
    satisfy the relation $f(v)=t^2f(u)$ if all are defined. In particular, the points $P=(u,1)$ and $Q=(v,t)$ lie on the twist $E_D$ of $E$ by $D=f(u)$, provided $D\ne0$. We must then control the class of $D$ modulo squares. To do so, we take $x_1\in\ZZ_p$ such that $f(x_1)f'(x_1)\in\ZZ_p^\times$ and such that $x_2-x_1$ has valuation $1$. Taking $L=f'(x_1)/f(x_1)$ and $J=f''(x_1)/f'(x_1)$, we have $t^2\equiv 1+L(x_2-x_1)\pmod{p^2}$ and $m\equiv1+(L-J)(x_2-x_1)\pmod{p^2}$, and hence
    \[ \frac{x_2m^2-x_1t^2}{x_2-x_1}\equiv 1+x_1(L-2J)\pmod{p}, \qquad \frac{m^3-t^2}{x_2-x_1}\equiv 2L-3J\pmod{p}. \]
    In particular, if $2L-3J$ is a unit, then $\lambda\in\ZZ_p$ and $u\equiv v\pmod{p}$. Explicitly, we have
    \[ 2L-3J = -2\cdot\frac{3ax_1^2+9bx_1-a^2}{f(x_1)f'(x_1)},
    \qquad u\equiv v\equiv R(x_1)\pmod p,\]
    where
    \[ R(x)=\frac{4a^2x+3ab-9bx^2}{2(3ax^2+9bx-a^2)}=:\frac{A(x)}{2B(x)}.\]
    We claim that there exists $c\in\FF_p$ satisfying $B(c)f'(c)\ne0$ and for which the quantities $f(c)\overline{D}'$ and $f(R(c))\overline{d}$ are both squares in $\FF_p^\times$.

    If this is the case, then taking $c_1\in\ZZ_p$ to be a lift of $c$ and setting $c_2=c_1+p$ gives corresponding values $s_1$ and $s_2$, congruent modulo $p$, for which $(c_i,s_i)\in E_{D'}(\QQ_p)$ by Hensel's lemma. As $E_{D'}(\QQ)$ is dense in $E_{D'}(\QQ_p)$ we can take points $(x_i,y_i)\in E_{D'}(\QQ)$ close to the $(c_i,s_i)$, giving $v_p(x_2-x_1)=1$. For this choice, the twist $D=f(u)\equiv f(R(c))\pmod p$ as above then has $D/d\in\QQ_p^{\times2}$ by Hensel's lemma. We also have $t\equiv1\pmod p$, so that $v_p(t-1)=v_p(t^2-1)=v_p(f'(x_1)(x_2-x_1))=1$. The points $P=(u,1)$ and $Q=(v,t)$ are then as required.
    
    To prove the claim, we first note that $f$ has no root modulo $p$; if this were the case, then $\#E_{\overline{d}}(\FF_p)$ would be even. Moreover, if $p\nmid a$, then $B$ is separable over $\overline{\FF}_p$ and coprime to $A$, since $\Disc(B)=3(4a^3+27b^2)$ and $aA+3bB=(4a^3+27b^2)x$. It follows that $f\circ R$ has poles precisely at the roots of $B$, each with multiplicity three. If instead $p\mid a$, then $R=-x/2$ and so $f$ and $f\circ R$ have disjoint simple roots. In either case, each of $f$, $f\circ R$ and $f\cdot (f\circ R)$ is a non-square in $\overline{\FF}_p(x)$.

    Writing $\chi$ for the quadratic character of $\FF_p$, we have that the number of $c$ satisfying the conditions of the claim is
    \[ \frac{1}{4}\mkern-8mu\sum_{\substack{c\in\FF_p\\ B(c)f'(c)\ne0}}\mkern-13mu
    (1+\chi(f(c)\overline{D}'))(1+\chi(f(R(c))\overline{d})),\]
    which is a quarter of
    \[
        \#\{c\in\FF_p:B(c)f'(c)\ne0\}\; + \mkern-8mu\sum_{\substack{c\in\FF_p\\ B(c)f'(c)\ne0}}\mkern-13mu\chi(f(c)\overline{D}')
       \; + \mkern-8mu\sum_{\substack{c\in\FF_p\\ B(c)f'(c)\ne0}}\mkern-13mu\chi(f(R(c))\overline{d})\; + \mkern-8mu\sum_{\substack{c\in\FF_p\\ B(c)f'(c)\ne0}}\mkern-13mu\chi(f(c)\overline{D}'f(R(c))\overline{d}).
    \]
    The first term has size $p+O(1)$, whilst the remaining three each have size $O(\sqrt p)$ by \cite[Theorem~5.41]{LidlNiederreiter1997}, which applies after clearing denominators. Therefore, there are $p/4+O(\sqrt p)$ suitable values for $c$.
\end{proof}

\subsection{Strategy and notation}
We shall prove in \S\ref{sec:solving_finite_field_generation} that, if $E$ is non-CM, then for every sufficiently large prime $p$, and every $d\in\FF_p^\times$ with $p\ne\#E_d(\FF_p)$, the finite-field generation problem for $E,d$ has a solution. In light of Propositions~\ref{prop:lifting-unram-twists} and \ref{prop:density-swap}, this will suffice to establish Theorem~\ref{thm:conditional_construction}. We begin by reducing this problem to a collection of prime-by-prime conditions. To this end, we introduce the following notation, which will remain in force for the remainder of this article.

\begin{notation}\label{not:sieve_sets} Fix a prime $p$ as above and let $d$ be an element of $\FF_p^\times$. \leavevmode
    \begin{enumerate}
        \item[(i)] $G=E_d(\FF_p)$, and $V_\ell=G/\ell G$ for every prime $\ell\mid\#G$.

        \item[(ii)] For $j=1,2$,
        \[ \Pc_j=\bigl\{\ell\mid\#G:\ \ell\text{ is prime and } \dim_{\FF_\ell}V_\ell=j\bigr\}. \]

        \item[(iii)] $\A$ denotes the set of $t$-coordinates of the affine points $(t,w)\in C_d(\FF_p)$ with $w\neq0$, that is,
        \[ \A=\bigl\{t\in\FF_p:\ g(t)\in d\cdot\FF_p^{\times2}\bigr\}. \]
        For each $t\in\A$ we fix $w_t\in\FF_p^\times$ satisfying $dw_t^2=g(t)$, and set $c_t=(t,w_t)\in C_d(\FF_p)$.

        \item[(iv)] For every prime $\ell\mid\#G$,
        \[ \A_\ell=\bigl\{t\in\A:\ P_1(c_t)\text{ and }P_2(c_t)\text{ span }V_\ell\bigr\}. \]

        \item[(v)] For every squarefree divisor $n$ of $\#G$,
        \[ \A_n=\bigcap_{\ell\mid n}\A_\ell , \]
        the empty intersection being $\A$, so that $\A_1=\A$.
    \end{enumerate}
\end{notation}

\begin{remark}
    The only other admissible choice in (iii) is $(t,-w_t)$, which, by Lemma~\ref{lem:twisted_morphisms}(i), replaces both $P_1(c_t)$ and $P_2(c_t)$ by their negatives. The subgroup they generate, and hence each of the sets $\A_\ell$ and $\A_n$, is therefore independent of this choice. 
    
    Also, the group $G$ is a product of at most two cyclic groups, so $V_\ell$ is an $\FF_\ell$-vector space of dimension $1$ or $2$ and every prime dividing $\#G$ lies in exactly one of $\Pc_1$ and $\Pc_2$.
\end{remark}

Throughout the following sections, we estimate sizes of various subsets of $\A$, so we begin with the size of $\A$.

\begin{lemma}\label{lem:size_Apd}
    We have $\#\A=p/2+O(\sqrt{p}),$ where the implied constant is independent of $d$ and depends only on $g_C$.
\end{lemma}

\begin{proof}
    Each $t\in\A$ gives two points of $C_d(\FF_p)$, while the fibres above the zeros of $g$ and above infinity contain at most $2g_C+4$ points. We then have $\#C_d(\FF_p)=2\#\A+O(1)$ and, since $C_d$ has genus $g_C$, the Hasse--Weil bound gives $\#C_d(\FF_p)=p+O(\sqrt{p})$ and the result.
\end{proof}





The following lemma turns the problem of generating $G$ into a collection of prime-by-prime spanning conditions.

\begin{lemma}\label{lem:prime_by_prime_condition}
    For $t\in\A$, the points $P_1(c_t)$ and $P_2(c_t)$ generate $G$ if and only if their images span $V_\ell$ for every prime $\ell\mid\#G$.
\end{lemma}

\begin{proof}
    The ``only if'' direction is immediate. For the ``if'' direction, we write $H=\langle P_1(c_t),P_2(c_t)\rangle$. If $H\ne G$, then $(G/H)/\ell(G/H)$ is a non-zero quotient of $V_\ell$ for any $\ell\mid \#G/H$. The images of $P_1(c_t)$ and $P_2(c_t)$ vanish in this quotient and so they cannot span $V_\ell$.
\end{proof}

Our heuristic is that the images of $P_1(c_t)$ and $P_2(c_t)$ in $V_\ell$ should behave as though chosen independently and uniformly at random. To formalise this, we use an abelian cover of $C_d$ over $\FF_p$ obtained by pulling back the isogeny $\pi_{E_d}-1$ of $E_d^2$. We detail this construction in the sequel, with the relevant general theory recalled in Appendix \ref{sec:abelian_covers}.

\section{Spanning conditions via abelian covers}\label{sec:spanning_conditions}
The auxiliary covers that will follow will be obtained by pulling back the isogeny $\pi_{E_d}-1$ along the morphism $\Phi=(\phi_1,\phi_2)\colon C_d\to E_d^2$. We first prove that pullbacks arising in this way from any separable isogeny are geometrically connected, so that the results in Appendix \ref{sec:abelian_covers} apply, before specialising and applying those results.

\subsection{Geometric connectedness}\label{subsec:geometric_connectedness}

For $d\in\FF_p^\times$, the isomorphisms $\psi_C$ and $\psi_E$ in the proof of Lemma~\ref{lem:twisted_morphisms} identify the homomorphism $(\phi_{1,*},\phi_{2,*})\colon\Jac(C_d)\to E_d^2$ with the homomorphism $v$ of (H2) over $\overline{\FF}_p$. We write $K=\ker(v)$ over $\overline{\FF}_p$ and $K^0$ for its identity component. The group $K/K^0$ is independent of $d$, and is trivial under (H3).

\begin{lemma}\label{lem:auxiliary_pullback_geometrically_connected}
    Let $B/\FF_p$ be an abelian variety, let $\lambda\colon B\to E_d^2$ be a separable isogeny and put $\Phi=(\phi_1,\phi_2)\colon C_d\to E_d^2.$ Define $X_\lambda$ by the Cartesian diagram
    \[
        \begin{tikzcd}
        X_\lambda\arrow[r]\arrow[d,"\rho_\lambda"']
        &B\arrow[d,"\lambda"]\\
        C_d\arrow[r,"\Phi"']
        &E_d^2.
        \end{tikzcd}
    \]
    If $\deg\lambda$ is coprime to $\#K/K^0$ as above, then $X_\lambda$ is geometrically connected over $\FF_p$. In particular, under \emph{(H3)}, $X_\lambda$ is geometrically connected for every separable isogeny $\lambda$.
\end{lemma}

\begin{proof}
    Set $k=\overline{\FF}_p$. We base-change all curves and morphisms to $k$ and suppress this from the notation. It is enough to prove that $X_\lambda$ is connected.

    Write $J=\Jac(C_d)$ and $v=(\phi_{1,*},\phi_{2,*})\colon J\to E_d^2$. Choose $c_0\in C_d(k)$ and let $\jmath\colon C_d\to J$ be the Abel--Jacobi map given by $\jmath(c)=[c-c_0]$. It follows that $v_i(\jmath(c))=\phi_i(c)-\phi_i(c_0)$, where $v_i=\phi_{i,*}$, for $i=1,2$. Hence, writing $\Phi_0=\Phi-\Phi(c_0)$, we have $v\circ\jmath=\Phi_0$.

    Define $J_\lambda$ and $C'$ by requiring both squares in the following diagram to be Cartesian:
    \[
        \begin{tikzcd}
        C'\arrow[r]\arrow[d,"\rho'"']
        &J_\lambda\arrow[r,"\pi_\lambda"]\arrow[d,"\psi_\lambda"']
        &B\arrow[d,"\lambda"]\\
        C_d\arrow[r,"\jmath"']\arrow[rr,bend right=20,"\Phi_0"']
        &J\arrow[r,"v"']
        &E_d^2.
        \end{tikzcd}
    \]
    Thus $J_\lambda=J\times_{E_d^2}B$ and $C'=C_d\times_{J}J_\lambda$. Since both squares are Cartesian, so is the outer rectangle (see \cite[Tag~001Y]{StacksProject}). Therefore $C'\cong C_d\times_{E_d^2}B$. Now choose $Q_0\in B(k)$ satisfying $\lambda(Q_0)=\Phi(c_0)$. Translation by $Q_0$ gives an isomorphism
    \[ C'\xrightarrow{\sim}X_\lambda,\qquad(c,Q)\longmapsto(c,Q+Q_0). \]
    Indeed, $\lambda(Q)=\Phi_0(c)$ if and only if $\lambda(Q+Q_0)=\Phi_0(c)+\Phi(c_0)=\Phi(c)$.

    Since $\lambda$ is a separable isogeny, it is finite étale. Its base-change $\psi_\lambda\colon J_\lambda\to J$ is therefore finite étale. If $J_\lambda$ is connected, then \cite[Proposition III.9.1]{MilneAbelianVarieties} shows that $C'\to C_d$ is connected. Since $C' \cong X_{\lambda}$, connectedness of $X_{\lambda}$ will follow from that of $J_\lambda$. The remainder of this proof is therefore devoted to proving that $J_{\lambda}$ is connected.

    The morphism $\pi_\lambda\colon J_\lambda\to B$ is the base-change of $v\colon J\to E_d^2$ along $\lambda$. Since $v$ is proper and surjective, $\pi_\lambda$ is proper and surjective (see \cite[Tags~01W4 and 01S1]{StacksProject}). Likewise, $\psi_\lambda$ is finite and surjective.

    Since $v$ and $\lambda$ are homomorphisms, $J_\lambda$ is a commutative group scheme. Let $J_\lambda^0$ be its identity component and write $\Pi=J_\lambda/J_\lambda^0$. As $B$ is irreducible and is the union of the finitely many closed sets of the form $\pi_\lambda(J_\lambda^0+x)$, we have $\pi_\lambda(J_\lambda^0)=B$. Hence $J_\lambda=J_\lambda^0+\ker(\pi_\lambda)$, where $K^0\times\{0\}\subseteq K\times\{0\}=\ker(\pi_\lambda)$, so $\Pi$ is a quotient of $K/K^0$. The same argument applied to $\psi_\lambda$, whose kernel is $\{0\}\times\ker(\lambda)$, shows that $\Pi$ is a quotient of $\ker(\lambda)$, of order $\deg\lambda$. As $\deg\lambda$ and $\#K/K^0$ are coprime, $\Pi$ is trivial and $J_\lambda$ is connected.
\end{proof}

\subsection{Frobenius and pullback covers}\label{subsec:abelian_cover}

Let $\pi_{E_d}$ denote the Frobenius endomorphism of $E_d/\FF_p$ and write $\Lc=\pi_{E_d}-1$, which is a separable isogeny with kernel $G=E_d(\FF_p)$ (see \cite[Corollary III.5.5]{Silverman2009}).

For a subgroup $U\le G$, write $\mu_U\colon E_d\to E_d/U$ for the quotient isogeny. As $U\subseteq\ker\Lc$, there is a unique isogeny $\Lc_U\colon E_d/U\to E_d$ over $\FF_p$ for which $\Lc=\Lc_U\circ\mu_U$. Moreover, $\Lc_U$ is separable with kernel containing only $\FF_p$-rational points. We identify $\mu_U(G)$ with $G/U$ in what follows. Note that we will primarily use $U=\{\Oc\}$, though we will take $U$ to be the $2$-primary part, $E_d(\FF_p)[2^\infty]$, in \S\ref{sec:CM}. 

For an unramified abelian cover $X\to C$ over $\FF_p$ and $c\in C(\FF_p)$, we write $\Fr^X_c$ for the Frobenius element of $c$ in the cover (see Definition~\ref{def:Frobenius_element}).

\begin{lemma}\label{lem:abelian_cover}
    Fix $U\le G$ and $R\in G^2$, and define $X^R_U$ by the Cartesian diagram
    \[
        \begin{tikzcd}
        X^R_U\arrow[r]\arrow[d,"\rho^R_U"']
        &(E_d/U)^2\arrow[d,"\Lc_U\times\Lc_U"]\\
        C_d\arrow[r,"\Phi-R"']
        &E_d^2.
        \end{tikzcd}
    \]
    If $\#G/U$ is coprime to $\#K/K^0$, then $X^R_U$ is geometrically connected with $\rho^R_U$ being unramified, abelian with Galois group $(G/U)^2$. Moreover, $\Fr^{X^R_U}_c$ is the image of $\Phi(c)-R$ in $(G/U)^2$ for every $c\in C_d(\FF_p)$. In particular, under \emph{(H3)}, this holds for every $U\le G$.
\end{lemma}

\begin{proof}
    The isogeny $\Lc_U\times\Lc_U$ is separable of degree $(\#G/U)^2$ with kernel $(G/U)^2$. For $R=(\Oc,\Oc)$, Lemma~\ref{lem:auxiliary_pullback_geometrically_connected}, applied with $B=(E_d/U)^2$ and $\lambda=\Lc_U\times\Lc_U$, shows that $X^{\Oc}_U$ is geometrically connected. For general $R$, choose $b_R\in(E_d/U)^2(\overline{\FF}_p)$ with $(\Lc_U\times\Lc_U)(b_R)=R$. The map $(c,b)\mapsto(c,b-b_R)$ is then an $\overline{\FF}_p$-isomorphism $X^{\Oc}_U\to X^R_U$, which shows that $X^R_U$ is also geometrically connected. Lemma~\ref{lem:pullback_isogeny}, with $\Phi-R$ in place of $\Phi$, gives all but the final assertion.

    For this claim, fix $c\in C_d(\FF_p)$ and $\widetilde{c}=(c,b)\in X^R_U(\overline{\FF}_p)$ lying above $c$. Choose $b'\in E_d^2(\overline{\FF}_p)$ with $\mu_U(b')=b$, where $\mu_U$ and the Frobenius endomorphisms act componentwise. We then have $\Lc(b')=\pi_{E_d}(b')-b'=\Phi(c)-R$. As $\mu_U$ is defined over $\FF_p$, this gives
    \[ \pi_{X^R_U}(\widetilde{c})=\bigl(c,\pi_{E_d/U}(b)\bigr)=\bigl(c,\mu_U(\pi_{E_d}(b'))\bigr)=\bigl(c,b+\mu_U(\Phi(c)-R)\bigr), \]
    which is the image of $\widetilde{c}$ under translation by $\mu_U(\Phi(c)-R)$. The claim then follows from Definition~\ref{def:Frobenius_element}.
\end{proof}

Combining Lemma~\ref{lem:abelian_cover} with the Chebotarev estimate of Lemma~\ref{lem:Frobenius_Chebotarev} shows that $\Phi(c)$ is equidistributed in the cosets of subgroups of $G^2$, up to bounded error depending only on $p$ (and $g_C$). 

\begin{proposition}\label{prop:coset_equidistribution}
    For $U$ as in Lemma~\ref{lem:abelian_cover}, with $H\le G^2$ a subgroup containing $U^2$ and a choice of $R\in G^2$, we have
    \[ \left|\#\{c\in C_d(\FF_p):\Phi(c)\in R+H\}-\frac{\#C_d(\FF_p)}{[G^2:H]}\right|\le(2g_C-2)\sqrt{p}. \]
\end{proposition}

\begin{proof}
    We have $\Phi(c)\in R+H$ if and only if the image of $\Phi(c)-R$ in $(G/U)^2$ lies in $H/U^2$, which is a subgroup of index $[G^2:H]$. By Lemma~\ref{lem:abelian_cover}, this image is $\Fr^{X^R_U}_c$, so the claim follows from Lemma~\ref{lem:Frobenius_Chebotarev} applied to the cover $X^R_U\to C_d$.
\end{proof}

\section{Simultaneous spanning conditions}\label{sec:simultaneous_spanning}

We now impose the spanning condition at several primes simultaneously, using Proposition~\ref{prop:coset_equidistribution}. Recall the sets $\A_\ell$ and $\A_n$ from Notation~\ref{not:sieve_sets}. If $q\in\Pc_2$, then $t\in\A_q$ precisely when the classes of $P_1(c_t)$ and $P_2(c_t)$ form a basis of $V_q$. If $r\in\Pc_1$, then $t\in\A_r$ if and only if $P_1(c_t)\notin rG$ or $P_2(c_t)\notin rG$.

We first introduce the following notation, which is needed for the proof of Corollary~\ref{cor:simultaneous}.

\begin{notation}\label{not:congruence_sets}
    Let $\Lambda$ be a finite set of primes and let $\pr_\Lambda\colon G\to G_\Lambda$ be the projection onto the $\Lambda$-primary part of $G$, applied componentwise to $G^2$. For $R\in G_\Lambda^2$ and a square-free divisor $n$ of $\#G$ coprime to every element of $\Lambda$, let $\C^R_n$ be the set of $c\in\{c_t,\iota(c_t)\}$ with $t\in\A_n$ such that $\pr_\Lambda(\Phi(c))=R$.
\end{notation}

When $\Lambda=\varnothing$, as is the case for the proof of Corollary~\ref{cor:main}, we have $R=\Oc$ and $\#\C^{\Oc}_n=2\#\A_n$. We also introduce notation for the main and error terms in our count of $\#\C^R_n$, hence of $\#\A_n$.

\begin{notation}
    For every positive square-free divisor $n$ of $\#G$, write
    \begin{align*}
        T(n)&=\frac{p}{2}\prod_{\substack{r\mid n\\r\in\Pc_1}}\left(1-\frac{1}{r^2}\right)\prod_{\substack{q\mid n\\q\in\Pc_2}}\left(1-\frac{1}{q}\right)\left(1-\frac{1}{q^2}\right),\\
        B(n)&=\sqrt{p}\,2^{\#\{r\in\Pc_1:r\mid n\}}\prod_{\substack{q\mid n\\q\in\Pc_2}}(2q+2).
    \end{align*}
\end{notation}

Our estimate is then as follows:

\begin{proposition}\label{prop:mixed_simultaneous_spanning}
    Let $U\le G$ be as in Lemma~\ref{lem:abelian_cover}, let $\Lambda$ be a finite set of primes and choose $R\in G_\Lambda^2$. For $n$ a positive square-free divisor of $\#G$ with $\gcd(n,\#U)=1$, and such that both $n$ and $\#U$ are coprime to every element of $\Lambda$, we have
    \[ \#\C^R_n=\frac{2T(n)}{(\#G_\Lambda)^2}+O(B(n)), \]
    with implied constant depending only on $g_C$. In particular, taking $\Lambda=\varnothing$, this yields $\#\A_n=T(n)+O(B(n))$.
\end{proposition}

\begin{proof}
    Since $n$ is square-free, we have $G/nG\cong\prod_{\ell\mid n}V_\ell$ and so that $\Gamma_n:=(G/nG)^2$ is isomorphic to $\prod_{\ell\mid n}V_\ell^2$. For each $\ell\mid n$, let $\Omega_\ell\subseteq V_\ell^2$ be the set of pairs spanning $V_\ell$. Writing $\gamma(c)$ for the image of $\Phi(c)$ in $\Gamma_n$, we then have that the images of $P_1(c)$ and $P_2(c)$ span $V_\ell$ for every prime $\ell\mid n$ if and only if $\gamma(c)$ lies in $\Omega=\prod_{\ell\mid n}\Omega_\ell\subseteq\Gamma_n$.
    
    For a subset $M$ of a finite group, we write $\mathbf{1}_M$ for its indicator function. If $r\in\Pc_1$, then a pair $P_1(c)$, $P_2(c)$ fails to span $V_r$ precisely when the images of both $P_i(c)$ vanish, meaning $\mathbf{1}_{\Omega_r}=\mathbf{1}_{V_r^2}-\mathbf{1}_{\{(\Oc,\Oc)\}}$. For $q\in\Pc_2$, we write $\PP(V_q)$ for the set of lines in $V_q$, so that
    \[ \mathbf{1}_{\Omega_q} =\mathbf{1}_{V_q^2}-\sum_{L\in\PP(V_q)}\mathbf{1}_{L\times L} +q\mathbf{1}_{\{(\Oc,\Oc)\}}. \]
    Indeed, a non-zero pair of vectors that fails to span $V_q$ lies in $L\times L$ for exactly one line $L$, whereas $(\Oc,\Oc)$ lies in all $q+1$ such subgroups. Multiplying these identities over $\ell\mid n$ gives
    \begin{equation}\label{eq:span1}
        \mathbf{1}_\Omega=\sum_{H\le\Gamma_n}a_H\mathbf{1}_H
    \end{equation}
    for some integers $a_H$. We note that the absolute values of the coefficients in the factor at $r\in\Pc_1$ sum to $2$, while those in the factor at $q\in\Pc_2$ sum to $1+(q+1)+q=2q+2$, giving
    \begin{equation}\label{eq:span-1}
        \sum_{H\le\Gamma_n}|a_H|\le2^{\#\{r\in\Pc_1:r\mid n\}}\prod_{\substack{q\mid n\\q\in\Pc_2}}(2q+2)=\frac{B(n)}{\sqrt{p}}.
    \end{equation}
    Summing \eqref{eq:span1} over $\Gamma_n$, and using that $\#\Omega_r=r^2-1$ and $\#\Omega_q=(q^2-1)(q^2-q)$, we obtain
    \begin{equation}\label{eq:span0}
        \sum_{H\le\Gamma_n}a_H\frac{\#H}{\#\Gamma_n}=\frac{\#\Omega}{\#\Gamma_n}=\prod_{\substack{r\mid n\\r\in\Pc_1}}\left(1-\frac{1}{r^2}\right)\prod_{\substack{q\mid n\\q\in\Pc_2}}\left(1-\frac{1}{q}\right)\left(1-\frac{1}{q^2}\right)=\frac{2T(n)}{p}.
    \end{equation}

    For $H\le\Gamma_n$, let $\widetilde{H}\le G^2$ be its preimage, so that $[G^2:\widetilde{H}]=[\Gamma_n:H]$. As $n$ is coprime to every element of $\Lambda$, we have $G_\Lambda=nG_\Lambda\subseteq nG$. Hence $G_\Lambda^2\subseteq\widetilde{H}$, so $\widetilde{H}=G_\Lambda^2\oplus K_H$ with $K_H:=\widetilde{H}\cap\ker(\pr_\Lambda)$. Likewise, as $\#U$ is coprime to $n$ and to every element of $\Lambda$, we have $U=nU\subseteq nG$ and $U\subseteq\ker(\pr_\Lambda)$, so $U^2\subseteq K_H$. Moreover,
    \[ \{x\in\widetilde{H}:\pr_\Lambda(x)=R\}=R+K_H, \]
    a coset of a subgroup of index $[\Gamma_n:H](\#G_\Lambda)^2$ in $G^2$. Let $N$ be the number of $c\in C_d(\FF_p)$ with $\pr_\Lambda(\Phi(c))=R$ and $\gamma(c)\in\Omega$. By \eqref{eq:span1},
    \[ N=\sum_{H\le\Gamma_n}a_H\,\#\{c\in C_d(\FF_p):\Phi(c)\in R+K_H\}. \]
    Applying Proposition~\ref{prop:coset_equidistribution} to each term, and then \eqref{eq:span0} and \eqref{eq:span-1}, we obtain
    \[ N=\frac{\#C_d(\FF_p)}{(\#G_\Lambda)^2}\cdot\frac{2T(n)}{p}+O(B(n)), \]
    with the error bounded in absolute value by $(2g_C-2)B(n)$.

    The points counted by $N$ but not lying in $\C^R_n$ are Weierstrass points and points above infinity, of which there are at most $2g_C+4$. Finally, the Hasse--Weil bound gives $\#C_d(\FF_p)=p+O(\sqrt{p})$, with implied constant $2g_C$. As $T(n)\le p/2$ and $B(n)\ge\sqrt{p}$, the first claim follows. The case $\Lambda=\varnothing$ then follows from $\#\C^{\Oc}_n=2\#\A_n$.
\end{proof}

Note that the main term $T(n)$ is what one would predict by regarding the images of $P_1(c_t)$ and $P_2(c_t)$ in each $V_\ell$ as independent and uniformly distributed. We also estimate the number of elements of $\A_n$ lost when we additionally require the images of $P_1(c_t)$ and $P_2(c_t)$ to span $V_q$ at further primes $q\in\Pc_2$.

\begin{lemma}\label{lem:one_prime_exclusion} Let $U\le G$ be as in Lemma~\ref{lem:abelian_cover}, let $n$ be a positive square-free divisor of $\#G$ and let $k$ be a positive square-free integer all of whose prime divisors belong to $\Pc_2$, with $\gcd(n,k)=1$ and $\gcd(nk,\#U)=1$. Then
    \[ \#(\A_n\setminus\A_k)\ll T(n)\sum_{q\mid k}\frac{1}{q}+B(n)\sum_{q\mid k}q. \]
    In particular, for every such positive square-free integer $k$, we have
    \[ \#(\A\setminus\A_k)\ll p\sum_{q\mid k}\frac{1}{q}+\sqrt{p}\sum_{q\mid k}q. \]
\end{lemma}

\begin{proof}
    For each $q\mid k$, we have $q\nmid n$ and $\A_{nq}=\A_n\cap\A_q$. Applying Proposition~\ref{prop:mixed_simultaneous_spanning} with $\Lambda=\varnothing$ to $n$ and $nq$ and subtracting gives
    \[ \#(\A_n\setminus\A_q)=T(n)\left(\frac{1}{q}+\frac{1}{q^2}-\frac{1}{q^3}\right)+O(qB(n))\ll\frac{T(n)}{q}+qB(n), \]
    where we used $B(nq)=(2q+2)B(n)$. Since $\A_k=\bigcap_{q\mid k}\A_q$, we have
    \[ \#(\A_n\setminus\A_k)\le\sum_{q\mid k}\#(\A_n\setminus\A_q), \]
    which proves the first estimate. Taking $n=1$ gives the second, since $\A_1=\A$, $T(1)=p/2$ and $B(1)=\sqrt{p}$.
\end{proof}

\section{Solving the finite-field generation problem}\label{sec:solving_finite_field_generation}

Here, we combine the estimates of \S\ref{sec:simultaneous_spanning} with a bound of Schoof to solve the finite-field generation problem for non-CM curves.

\begin{theorem}\label{thm:simultaneous_spanning_non_CM}
    Assume that $E/\QQ$ is a non-CM elliptic curve and that $C$ satisfies hypotheses \emph{(H0)--(H3)}. There exist constants $c_E>0$ and $p_0(E,C)$ such that, for every prime $p>p_0(E,C)$ and $d\in\FF_p^\times$ with $p\nmid \#G$, we have
    \begin{equation}\label{eq:intersection_we_need}
        \#\A_n\ge c_E\frac{p}{\log\log p},
    \end{equation}
    where $n$ is the product of the distinct prime divisors of $\#G$. In particular, for every prime $p>p_0(E,C)$ and every such $d\in\FF_p^\times$, there exists $t\in\A$ for which $P_1(c_t)$ and $P_2(c_t)$ generate $E_d(\FF_p)$.
\end{theorem}

\begin{remark}
    The constant $p_0(E,C)$ also depends on $\phi_1$ and $\phi_2$; we need $p$ sufficiently large to ensure the conclusions of (H2) and (H3) hold.
\end{remark}

The counting arguments below assume that $p\nmid\#G$ throughout, but the non-CM hypothesis is used only in Lemma~\ref{lem:bound_two_dimensional_primes} and the proof of Theorem~\ref{thm:simultaneous_spanning_non_CM}. Likewise, (H3) is used only to apply Proposition~\ref{prop:mixed_simultaneous_spanning} and Lemma~\ref{lem:one_prime_exclusion} with $U=\{\Oc\}$.

We first note that applying Proposition~\ref{prop:mixed_simultaneous_spanning} directly with $n$ as in the statement of the theorem gives the error
\begin{equation*}
    B(n)=\sqrt{p}\,2^{\#\Pc_1}\prod_{q\in\Pc_2}(2q+2),
\end{equation*}
which the available bounds do not show to be smaller than the main term $T(n)$. We therefore impose the conditions at primes in $\Pc_2$ in stages, leaving the largest prime until last. To this end, we set the following notation.

\begin{notation}
    Set $y=\frac{1}{16}\log p$ and, for every real $X\ge2$, write
    \begin{equation*}
        n_X=\prod_{r\in\Pc_1}r \prod_{\substack{q\in\Pc_2\\q<X}}q.
    \end{equation*}
    We will say that a prime in $\Pc_{2}$ is \emph{small} if $q <y.$ We will write $\tau(n)$ for the number of positive divisors of $n$.
\end{notation}

\subsection{Small primes}\label{subsec:small_primes}

We begin by counting the elements for which the images of $P_1(c_t)$ and $P_2(c_t)$ span $V_\ell$ at every prime in $\Pc_1$ and at the small primes in $\Pc_2$. We apply Proposition~\ref{prop:mixed_simultaneous_spanning} with $n=n_y$, where $y=\frac{1}{16}\log p$.

\begin{lemma}\label{lem:small_prime_error}
    We have $B(n_y)\ll p^{2/3}$.
\end{lemma}

\begin{proof}
    Set $m_y=\prod_{\substack{q\in\Pc_2\\q<y}}q$ and $W_1=\prod_{r\in\Pc_1}r$ so that $n_y=W_1m_y$. Since $W_1$ is square-free, then
    \[ B(n_y)=\sqrt{p}\,\tau(W_1)\prod_{q\mid m_y}(2q+2). \]
    We now bound the terms appearing in this expression. First, we have
    \begin{equation*}\label{eq:local_error_product}
        \prod_{q\mid m_y}(2q+2)\le\prod_{q\mid m_y}4q=m_y\tau(m_y)^2 \quad\text{and}\quad m_y\le\prod_{\substack{\ell<y\\\ell\text{ prime}}}\ell\le4^y=p^{(\log4)/16}.
    \end{equation*}
    In addition, $W_1$ and $m_y$ are coprime and $W_1m_y\mid\#G$. As a result,
    \begin{equation*}\label{eq:combined_divisor_bound}
        \tau(W_1)\tau(m_y)^2 \le\tau(W_1)^2\tau(m_y)^2 =\tau(W_1m_y)^2 \le\tau(\#G)^2 \ll(\#G)^{1/16} \ll p^{1/16},
    \end{equation*}
    where the penultimate bound follows from $\tau(n)\ll_\varepsilon n^\varepsilon$ with $\varepsilon=1/32$, and the last follows from the Hasse--Weil bound. Substituting these into the expression for $B(n_y)$ gives the required result.
\end{proof}

We next give a lower bound for the main term.

\begin{lemma}\label{lem:small_prime_main_term}
    We have $T(n_y)\gg p/\log\log p$.
\end{lemma}

\begin{proof}
    By definition,
    \[ T(n_y)=\frac{p}{2}\prod_{\substack{q\in\Pc_2\\q<y}}\left(1-\frac{1}{q}\right)\prod_{\ell\mid n_y}\left(1-\frac{1}{\ell^2}\right). \]
    Using $\prod_{\ell\mid n_y}(1-1/\ell^2)\ge6/\pi^2$, we deduce
    \[ T(n_y)\ge\frac{3p}{\pi^2}\prod_{\substack{q\in\Pc_2\\q<y}}\left(1-\frac{1}{q}\right)\ge\frac{3p}{\pi^2}\prod_{\substack{\ell<y\\\ell\text{ prime}}}\left(1-\frac{1}{\ell}\right). \]
    By Mertens' product theorem \cite[Theorem~429]{HardyWright}, the last product is $\gg1/\log y$. Hence
    \[ T(n_y)\gg p/\log y\gg p/\log\log p. \qedhere \]
\end{proof}

Under (H3), combining the bounds for the main term and the error gives the following count.

\begin{proposition}\label{prop:small_prime_spanning}
    Suppose that \emph{(H3)} holds. We have
    \[ \#\A_{n_y}\gg p/\log\log p. \]
\end{proposition}

\begin{proof}
    Proposition~\ref{prop:mixed_simultaneous_spanning} and Lemma~\ref{lem:small_prime_error} give $\#\A_{n_y}=T(n_y)+O(p^{2/3})$. By Lemma~\ref{lem:small_prime_main_term}, the error has absolute value at most $\frac{1}{2}T(n_y)$ for sufficiently large $p$. Thus $\#\A_{n_y}\ge\frac{1}{2}T(n_y)\gg p/\log\log p$.
\end{proof}

\subsection{Large primes}\label{subsec:large_primes}

If every prime in $\Pc_2$ is smaller than $y$, then we are done by Proposition~\ref{prop:small_prime_spanning}. Otherwise, we write $q^*=\max\Pc_2$ and impose the additional requirement that the images of $P_1(c_t)$ and $P_2(c_t)$ span $V_q$ at every prime $q\in\Pc_2$ with $y\le q<q^*$. We explain how to do so while retaining a positive proportion of $\A_{n_y}$, with the remaining prime $q^*$ left to be treated in the sequel.

We will estimate the number of elements removed using Lemma~\ref{lem:one_prime_exclusion}. To apply it, we first record some bounds on the remaining primes.
\begin{lemma}\label{lem:P2_structure}
    The following hold:
    \begin{enumerate}
        \item[(i)] $\prod_{q\in\Pc_2}q\le\sqrt{p}+1$;
        \item[(ii)] For every real $X\ge3$, $\#\{q\in\Pc_2:q\ge X\}\le\frac{\log(\sqrt{p}+1)}{\log X}$;
        \item[(iii)] For every real $X\ge3$, $\sum_{\substack{q\in\Pc_2\\q\ge X}}\frac{1}{q}\le\frac{\log(\sqrt{p}+1)}{X\log X}$.
    \end{enumerate}
\end{lemma}

\begin{proof}
    Write $G\cong\ZZ/n_1\ZZ\oplus\ZZ/n_2\ZZ$, with $n_1\mid n_2$. A prime $q$ belongs to $\Pc_2$ precisely when $q\mid n_1$. The Hasse--Weil bound therefore gives
    \[ \prod_{q\in\Pc_2}q\le n_1\le\sqrt{n_1n_2}=\sqrt{\#G}\le\sqrt{p}+1, \]
    proving (i). For $X\ge3$, write $k=\#\{q\in\Pc_2:q\ge X\}$. By (i),
    \[ X^k\le\prod_{\substack{q\in\Pc_2\\q\ge X}}q\le\sqrt{p}+1. \]
    Taking logarithms gives (ii). Finally, each summand in (iii) is at most $1/X$, so the sum is at most $k/X$. Part (iii) follows from (ii).
\end{proof}

We now impose the requirements at the primes between $y$ and $q^*$. To this end, we fix
\[ k=\prod_{\substack{q\in\Pc_2\\y\le q<q^*}}q, \]
and consider $\A_{n_yk}$, which consists of those $t\in\A$ for which the images of $P_1(c_t)$ and $P_2(c_t)$ span $V_\ell$ at every prime $\ell\ \mid \#G$ except possibly $q^*$.

\begin{proposition}\label{prop:all_but_largest_prime}
    Suppose that \emph{(H3)} holds. We have $\#\A_{n_yk}\gg p/\log\log p$.
\end{proposition}

\begin{proof}
    By the proof of Proposition~\ref{prop:small_prime_spanning}, we have $\#\A_{n_y}\ge\frac{1}{2}T(n_y)$ for sufficiently large $p$. Since $\A_{n_yk}=\A_{n_y}\cap\A_k$, it suffices to prove that $\#(\A_{n_y}\setminus\A_k)\le\frac{1}{4}T(n_y)$. Indeed, this would give $\#\A_{n_yk}\ge\frac{1}{4}T(n_y)$ which is $\gg p/\log\log p$ by Lemma~\ref{lem:small_prime_main_term}.

    The integers $n_y$ and $k$ are coprime, so Lemma~\ref{lem:one_prime_exclusion} gives
    \[ \#(\A_{n_y}\setminus\A_k)\ll T(n_y)\sum_{q\mid k}\frac{1}{q}+B(n_y)\sum_{q\mid k}q. \]
    Taking $y=\frac{1}{16}\log p$ in Lemma~\ref{lem:P2_structure}(iii) gives
    \[ \sum_{q\mid k}\frac{1}{q}\le\frac{\log(\sqrt{p}+1)}{y\log y}\ll\frac{1}{\log\log p}. \]
    
    To bound the second sum, note that every prime $q\mid k$ is smaller than $q^*$. For such $q$, Lemma~\ref{lem:P2_structure}(i) then gives $q^2\le qq^*\le\sqrt{p}+1$, and hence $q\ll p^{1/4}$. Lemma~\ref{lem:P2_structure}(ii) then gives
    \[ \sum_{q\mid k}q\ll p^{1/4}\frac{\log(\sqrt{p}+1)}{\log y}\ll p^{1/4}\log p. \]
    Substituting these estimates into the bound for $\#(\A_{n_y}\setminus\A_k)$ and using $B(n_y)\ll p^{2/3}$, we obtain
    \[ \frac{\#(\A_{n_y}\setminus\A_k)}{T(n_y)} \ll\frac{1}{\log\log p}+\frac{p^{11/12}\log p}{T(n_y)} \ll\frac{1}{\log\log p}+\frac{\log p\log\log p}{p^{1/12}}, \]
    where the last inequality uses Lemma~\ref{lem:small_prime_main_term}. This tends to zero, so $\#(\A_{n_y}\setminus\A_k)\le\frac{1}{4}T(n_y)$ for sufficiently large $p$. Consequently, $\#\A_{n_yk}=\#\A_{n_y}-\#(\A_{n_y}\setminus\A_k)\ge\frac{1}{2}T(n_y)-\frac{1}{4}T(n_y)=\frac{1}{4}T(n_y)$ which is $\gg p/\log\log p$, as required.
\end{proof}

\subsection{The largest prime}\label{subsec:largest_prime}

Proposition~\ref{prop:all_but_largest_prime} shows that $\#\A_{n_yk} \gg p/\log\log p$, so the images of $P_1(c_t)$ and $P_2(c_t)$ span $V_\ell$ at every relevant prime, except possibly $q^*$. We now consider this last prime separately.

Applying Lemma~\ref{lem:one_prime_exclusion} with $k=q^*$ gives
\[ \#(\A_{n_yk}\setminus\A_{q^*})\le\#(\A\setminus\A_{q^*})\ll\frac{p}{q^*}+q^*\sqrt{p}. \]
Since $q^*\ge y=\frac{1}{16}\log p$, the first term is at most $16p/\log p$. The difficulty then lies in the second term; the bound $q\ll p^{1/4}$ used in the proof of Proposition~\ref{prop:all_but_largest_prime} need not hold for $q=q^*$. Indeed, the Hasse--Weil bound gives only $q^*\le\sqrt{p}+1$, and hence $q^*\sqrt{p}=O(p)$, giving an upper bound of order $p$ for the number of elements excluded, while Proposition~\ref{prop:all_but_largest_prime} guarantees only $\#\A_{n_yk}\gg p/\log\log p$. These estimates therefore do not leave a positive proportion of $\A_{n_yk}$ after imposing the requirement at $q^*$. In other words, we need a sharper upper bound for $q^*$, which we obtain under the non-CM assumption.

\begin{lemma}\label{lem:bound_two_dimensional_primes}
    Assume that $E/\QQ$ has no complex multiplication. We have $q\ll_E\sqrt{p}(\log\log p)^2/\log p$ uniformly over $d\in\FF_p^\times$ and $q\in\Pc_2$, as $p$ ranges over primes of good reduction.
\end{lemma}

\begin{proof}
    Write $E_d(\FF_p)\cong\ZZ/n_1\ZZ\times\ZZ/n_2\ZZ$, with $n_1\mid n_2$. Let $\Delta_p$ denote the discriminant of the $\FF_p$-endomorphism ring of the reduction of $E$, as in the proof of \cite[Theorem~1.1]{Schoof1991}. By \cite[Corollary~2.4]{Schoof1991}, there is a constant $C'_E>0$ such that
    \[ |\Delta_p|\ge C'_E\frac{(\log p)^2}{(\log\log p)^4}. \]
    The reduction of $E$ and its quadratic twists have isomorphic $\FF_p$-endomorphism rings, from which we deduce that they have the same discriminant. In particular, the aforementioned lower bound also applies to $E_d$, independently of $d$.

    Arguing as in the proof of \cite[Theorem~1.1]{Schoof1991} gives
    \[ n_2\ge\frac{1}{2}\sqrt{|\Delta_p|}(\sqrt{p}-1)\gg_E\sqrt{p}\,\frac{\log p}{(\log\log p)^2}, \]
    uniformly in $d$. Since $n_1n_2=\#E_d(\FF_p)$, the Hasse--Weil bound gives
    \[ n_1=\frac{\#E_d(\FF_p)}{n_2}\le\frac{(\sqrt{p}+1)^2}{n_2}\ll_E\sqrt{p}\,\frac{(\log\log p)^2}{\log p}. \]
    The result follows because every $q\in\Pc_2$ divides $n_1$.
\end{proof}

\begin{remark} \label{rem:schoof's_estimate_fails_CM}
    No analogue of Lemma~\ref{lem:bound_two_dimensional_primes} is expected for CM elliptic curves. Schoof explains the obstruction in \cite[Remark~2.6]{Schoof1991}. Consider the curve $E:y^2=x^3-x,$ which has complex multiplication by $\ZZ[i]$. If $p=(4n)^2+1$ is prime, then $E(\FF_p) \cong \ZZ/4n\ZZ \times \ZZ/4n\ZZ$. In this case, $n_1=n_2= 4n=\sqrt{p-1},$ so the logarithmic improvement supplied by Schoof's theorem in the non-CM case cannot be expected here.

    Under Schinzel's Hypothesis (see \cite{SchinzelSierpinski1958}), there are infinitely many values of $p,n$ as above such that $n$ is also prime. In such a case, $n\in\Pc_2$ and $n=\frac{1}{4}\sqrt{p-1}$. This would contradict any bound of the shape
    \[ q \le C_E\sqrt{p}\,\frac{(\log\log p)^2}{\log p}, \]
    so the corresponding statement for CM curves is expected to be false in general.
\end{remark}

We can now combine the preceding estimates to obtain the main result of this section.

\begin{proof}[Proof of Theorem~\ref{thm:simultaneous_spanning_non_CM}]
    Set $y=\frac{1}{16}\log p$. If every prime in $\Pc_2$ is smaller than $y$, then $n=n_y$, and the required lower bound follows from Proposition~\ref{prop:small_prime_spanning}.

    Otherwise, write $q^*=\max\Pc_2$ and $k=\prod_{\substack{q\in\Pc_2\\y\le q<q^*}}q$, so that $n=n_ykq^*$. As in the proof of Proposition~\ref{prop:all_but_largest_prime}, we have $\#\A_{n_yk}\ge\frac{1}{4}T(n_y)$. It remains to bound $\#(\A_{n_yk}\setminus\A_{q^*})$.

    Since $\A_{n_yk}\subseteq\A$, Lemma~\ref{lem:one_prime_exclusion} gives
    \[ \#(\A_{n_yk}\setminus\A_{q^*})\le\#(\A\setminus\A_{q^*})\ll\frac{p}{q^*}+q^*\sqrt{p}. \]
    Using $q^*\ge y$ for the first term and Lemma~\ref{lem:bound_two_dimensional_primes} for the second, we obtain
    \[ \#(\A_{n_yk}\setminus\A_{q^*})\ll_E\frac{p}{\log p}+p\frac{(\log\log p)^2}{\log p}\ll_E\frac{p(\log\log p)^2}{\log p}. \]
    By Lemma~\ref{lem:small_prime_main_term}, we have $\#(\A_{n_yk}\setminus\A_{q^*})/T(n_y)\ll_E(\log\log p)^3/\log p$, which tends to zero. In particular, $\#(\A_{n_yk}\setminus\A_{q^*})\le\frac{1}{8}T(n_y)$ for sufficiently large $p$. Since $\A_n=\A_{n_yk}\cap\A_{q^*}$, it follows that
    \[ \#\A_n=\#\A_{n_yk}-\#(\A_{n_yk}\setminus\A_{q^*})\ge\frac{1}{4}T(n_y)-\frac{1}{8}T(n_y)=\frac{1}{8}T(n_y)\gg\frac{p}{\log\log p}. \]
    All estimates are uniform in $d$. The final assertion follows from Lemma~\ref{lem:prime_by_prime_condition}.
\end{proof}

\subsection{Prescribing finitely many components}\label{subsec:prescribed}
As will be needed for the proof of Corollary~\ref{cor:simultaneous}, we also give a version of Theorem~\ref{thm:simultaneous_spanning_non_CM} in which the components of $P_1(c)$ and $P_2(c)$ at finitely many primes are prescribed exactly.

\begin{proposition}\label{prop:congruence_generation}
    Assume that $E/\QQ$ has no complex multiplication and that all of \emph{(H0)--(H3)} hold. Let $\Lambda$ be a finite set of primes and fix $\kappa\ge1$. We have
    \[ \#\C^R_n\gg_{E,\kappa}\frac{p}{\log\log p} \]
    uniformly over $d\in\FF_p^\times$ for which $p\nmid\#G$ and $\#G_\Lambda\le\kappa$, and $R\in G_\Lambda^2$, where $n$ is the product of the primes dividing $\#G$ that do not lie in $\Lambda$.
\end{proposition}

\begin{proof}
    Let $n_y^\Lambda$ be the product of primes dividing $n_y$ that do not lie in $\Lambda$. For sufficiently large $p$, every element of $\Lambda$ is smaller than $y=\frac{1}{16}\log p$. Hence, with $q^*$ and $k$ as in \S\ref{subsec:largest_prime}, wherein we set $q^*=k=1$ if every prime in $\Pc_2$ is smaller than $y$, we have $n=n_y^\Lambda kq^*$.

    By Lemmas \ref{lem:small_prime_main_term} and \ref{lem:small_prime_error}, we have $T(n_y^\Lambda)\ge T(n_y)\gg p/\log\log p$ and $B(n_y^\Lambda)\le B(n_y)\ll p^{2/3}$. Proposition~\ref{prop:mixed_simultaneous_spanning} therefore gives $\#\C^R_{n_y^\Lambda}\ge T(n_y^\Lambda)/\kappa^2$ for sufficiently large $p$.

    It remains to bound the losses. A point of $\C^R_{n_y^\Lambda}\setminus\C^R_n$ lies above an element of $\A_{n_y^\Lambda}$ at which the spanning condition fails at some prime dividing $kq^*$, so above an element of $(\A_{n_y^\Lambda}\setminus\A_k)\cup(\A\setminus\A_{q^*})$. The estimates in the proofs of Proposition~\ref{prop:all_but_largest_prime} and Theorem~\ref{thm:simultaneous_spanning_non_CM}, with $n_y^\Lambda$ in place of $n_y$, therefore give
    \[ \#\bigl(\C^R_{n_y^\Lambda}\setminus\C^R_n\bigr)\le2\#(\A_{n_y^\Lambda}\setminus\A_k)+2\#(\A\setminus\A_{q^*})\ll_E\frac{T(n_y^\Lambda)}{\log\log p}+p^{11/12}\log p+\frac{p(\log\log p)^2}{\log p}. \]
    The right-hand side is at most $T(n_y^\Lambda)/(2\kappa^2)$ for sufficiently large $p$, so $\#\C^R_n\ge T(n_y^\Lambda)/(2\kappa^2)\gg_{E,\kappa}p/\log\log p$.
\end{proof}

\section{Mestre's construction and non-CM curves}\label{sec:mestre}

Here, we first give the proof of Theorem~\ref{thm:conditional_construction}, which now follows easily from Theorem~\ref{thm:simultaneous_spanning_non_CM} alongside Propositions~\ref{prop:lifting-unram-twists} and ~\ref{prop:density-swap}. We will then detail Mestre's construction, first checking the hypotheses (H0)--(H3) and then deducing Theorems~\ref{thm:main}, \ref{thm:simultaneous} and \ref{thm:counting_dense_twists}.

\begin{theorem}\label{thm:conditional_construction_body}
    Let $E/\QQ$ be a non-CM elliptic curve and suppose that there exists a curve $C$ satisfying hypotheses \emph{(H0)}--\emph{(H3)}. Then $\Kum(E\times E)(\QQ)$ is dense in $\Kum(E\times E)(\QQ_p)$ for all sufficiently large primes $p$.
\end{theorem}

\begin{proof}
    By Theorem~\ref{thm:Pannekoek}, it suffices to show that, for $p$ sufficiently large, $u\in \ZZ_p^\times$ a non-square and choice of $d\in \{1,u,p,pu\}$, there exists $D\in\QQ$ with $D/d\in \QQ_p^{\times2}$ such that $E_D(\QQ)$ is dense in $E_D(\QQ_p)$. As the non-CM hypothesis guarantees that $ab\ne0$, the ramified cases are handled by Proposition~\ref{prop:ramified-twists}.

    For the unramified cases, we may assume $p\ne\#E_{\overline{d}}(\FF_p)$ by Proposition~\ref{prop:density-swap}. Theorem~\ref{thm:simultaneous_spanning_non_CM} then gives $\gg p/\log\log p$ solutions to the corresponding finite-field generation problem. For sufficiently large $p$, Lemma~\ref{lem:twisted_morphisms} shows that the reduction $\phi_1\colon C_{\overline{d}}\to E_{\overline{d}}$ has degree $\deg\phi_1<p$. In particular, this reduced map is separable and so Riemann--Hurwitz shows that its ramification divisor has degree $2g_C-2$. Therefore, we may choose a solution at which $\phi_1$ is unramified and conclude by Proposition~\ref{prop:lifting-unram-twists}.
\end{proof} 

\subsection{Mestre's construction and Corollary~\ref{cor:main}}\label{subsec:mestre-construction}

Throughout this subsection, we fix an elliptic curve $E/\QQ\colon y^2=f(x)=x^3+ax+b$ with $a,b\in\ZZ$ and $ab\neq0$. To apply Theorem~\ref{thm:conditional_construction}, we produce, following Mestre, a genus-$6$ hyperelliptic curve $C$ with two morphisms to $E$, so that a single rational point on $C_d$ produces two points on $E_d$.

The hyperelliptic curve $C$ arises naturally from a pullback of function fields. First, write
\[
    \begin{aligned}
        h(t)&=t^2+1,\\
        N(t)&=t^4+t^2+1,\\
        x_1(t)&=-\frac{bN(t)}{at^2h(t)},\\
        x_2(t)&=t^2x_1(t)=-\frac{bN(t)}{ah(t)}.
    \end{aligned}
\]
We then define $C/\QQ$ to be the smooth projective curve whose function field is the compositum of $\QQ(E)=\QQ(x,y)$ and $\QQ(t)$ over $\QQ(x)$, where $x=x_1(t)$. That is to say $\QQ(C)=\QQ(t,y)$, subject to $y^2=f(x_1(t))$. We write
\[ g(t)=-ab\,h(t)\bigl(b^2N(t)^3+a^3t^4h(t)^2\bigr) \]
and show that this gives a defining hyperelliptic polynomial of $C$.

\begin{lemma}\label{lem:mestre_curve}
    The curve $C/\QQ$ admits an affine model $w^2=g(t)$, where $g(t)\in\ZZ[t]$ is square-free of degree $14$. In particular, $C$ is a hyperelliptic curve of genus $6$ and thereby satisfies \emph{(H0)}.
\end{lemma}

\begin{proof}
    Substituting $x=x_1(t)$ into $f(x)$ and using $N(t)-t^2h(t)=1$ gives
    \[ f(x_1(t))=-\frac{b^3N(t)^3}{a^3t^6h(t)^3}+b\,\frac{t^2h(t)-N(t)}{t^2h(t)}=-\frac{b}{a^3t^6h(t)^3}\bigl(b^2N(t)^3+a^3t^4h(t)^2\bigr). \]
    Set $w=a^2t^3h(t)^2y$. It follows that
    \[ \QQ(C)=\QQ(t,w), \qquad w^2=a^4t^6h(t)^4f(x_1(t))=-ab\,h(t)\bigl(b^2N(t)^3+a^3t^4h(t)^2\bigr)=g(t). \]

    Since $a,b\in\ZZ$, we have $g(t)\in\ZZ[t]$, and its leading coefficient is $-ab^3\neq0$, so $g(t)$ has degree $14$. A direct calculation gives $\Disc(g)=-2^{14}a^{50}b^{50}(4a^3+27b^2)^6$. Since $ab\neq0$ and $E$ is non-singular, the right-hand side is non-zero. It follows that $g(t)$ is square-free of degree $14=2\cdot6+2$.
\end{proof}

The pullback construction also gives two natural morphisms from $C$ to $E$, one of which we obtain from the other by precomposition with an automorphism of $C$. Indeed, noting that $h(t^{-1})=t^{-2}h(t)$ and $N(t^{-1})=t^{-4}N(t)$, we have $g(t^{-1})=t^{-14}g(t)$, so
\[ \tau\colon C\to C,\qquad (t,w)\mapsto(t^{-1},t^{-7}w) \]
is an automorphism of $C$ defined over $\QQ$. We then have:

\begin{lemma}\label{lem:mestre_quotients}
    The formulas
    \[ \phi_1(t,w)=\left(x_1(t),\frac{w}{a^2t^3h(t)^2}\right), \qquad \phi_2(t,w)=\left(x_2(t),\frac{w}{a^2h(t)^2}\right) \]
    define degree-$4$ morphisms $\phi_1,\phi_2\colon C\to E$ over $\QQ$ satisfying $\phi_2=\phi_1\circ\tau$ and $\phi_i\circ\iota=[-1]\circ\phi_i$ for $i=1,2$. In particular, $C$ satisfies \emph{(H1)}.
\end{lemma}

\begin{proof}
    Above, we wrote $\QQ(C)=\QQ(t,y)$ with $y=w/(a^2t^3h(t)^2)$, where the pair $(x_1(t),y)$ lies on $E$ and therefore induces an inclusion $\QQ(E)\simeq\QQ(x_1(t),y)\hookrightarrow\QQ(C)$. The corresponding morphism $\phi_1\colon C\to E$ has degree $4$ since
    \[ [\QQ(C)\colon\QQ(x_1(t),y)]=\frac{[\QQ(C)\colon\QQ(t)]\,[\QQ(t)\colon\QQ(x_1(t))]}{[\QQ(x_1(t),y)\colon\QQ(x_1(t))]}=\frac{2\cdot4}{2}=4. \]
    We also have $x_1(t^{-1})=t^2x_1(t)=x_2(t)$ and $t^{-7}w/\bigl(a^2t^{-3}h(t^{-1})^2\bigr)=w/(a^2h(t)^2)$, so $\phi_1\circ\tau$ is given by the displayed formula for $\phi_2$. As $\tau$ is an automorphism, $\phi_2$ is also a morphism of degree $4$. Finally, the hyperelliptic involution $\iota\colon(t,w)\mapsto(t,-w)$ changes the sign of the $y$-coordinate of $\phi_i(t,w)$ and fixes its $x$-coordinate, so $\phi_i\circ\iota=[-1]\circ\phi_i$ for $i=1,2$.
\end{proof}

It remains to verify hypotheses (H2) and (H3) for this construction. Before doing so, we note that the models $y^2=x^3+ax+b$ and $w^2=g(t)$ have smooth reduction modulo $p$ and that the formulas of Lemma~\ref{lem:mestre_quotients} define degree-$4$ morphisms between their reductions over $\FF_p$, provided that $p\nmid 2ab(4a^3+27b^2)$.

\begin{lemma}\label{lem:mestre_H2}
    Let $p\nmid 2ab(4a^3+27b^2)$ be a prime. Then, over $\FF_p$, $v=(\phi_{1,*},\phi_{2,*})\colon\Jac(C)\to E^2$ is surjective with geometrically connected kernel. In particular, $C$ satisfies \emph{(H2)} and \emph{(H3)}.
\end{lemma}

\begin{proof}
    Both properties may be checked over $k=\overline{\FF}_p$, so we base-change all curves and morphisms to $k$ and suppress this from the notation. We write $J=\Jac(C)$ and, for $i=1,2$, we set $u_i=\phi_i^*\colon E\to J$ and $v_i=\phi_{i,*}\colon J\to E$, so that $v=(v_1,v_2)$. By \cite[Lemma~3.1]{KonstantinouMorgan2024}, whose proof remains valid in positive characteristic, $u_i$ and $v_i$ are dual under the canonical principal polarisations. We define $u\colon E^2\to J$ by $u(P,Q)=u_1(P)+u_2(Q)$ so that, if $u$ has trivial kernel, then it is a closed immersion and thereby identifies $E^2$ with an abelian subvariety $J'=u(E^2)$ of $J$. Dualising the exact sequence $0\to E^2\xrightarrow{u}J\to J/J'\to0$ would then give
    \[ 0\to(J/J')^\vee\to J^\vee\xrightarrow{u^\vee}(E^2)^\vee\to0, \]
    see \cite[\S11.3.1(7)]{KollarLieblichOlssonSawin2023}. Under the canonical principal polarisations, $u^\vee$ corresponds to $v$, so $v$ would be surjective with $\ker(v)\cong(J/J')^\vee$ connected. We therefore show that $u$ indeed has trivial kernel.

    First, let $\sigma\colon C\to C$ be the automorphism $(t,w)\mapsto(-t,w)$. From the formulas in Lemma~\ref{lem:mestre_quotients}, $\phi_1\circ\sigma=[-1]\circ\phi_1$ and $\phi_2\circ\sigma=\phi_2$, so $\sigma^*\circ u_1=u_1\circ[-1]$ and $\sigma^*\circ u_2=u_2$. Hence, if $u(P,Q)=0$, then
    \[ 0=u(P,Q)-\sigma^*u(P,Q)=u_1(2P), \qquad 0=u(P,Q)+\sigma^*u(P,Q)=u_2(2Q). \]
    From the formulas in Lemma~\ref{lem:mestre_quotients}, $x_1(t)+b/a=-b/(a(t^4+t^2))$ vanishes to order $4$ at each of the two points at infinity of $C$, which lie over $t=\infty$ and are unramified for $t$, while $\phi_1(\infty_j)=(-b/a,y_j)$ with $y_j^2=f(-b/a)=-b^3/a^3\neq0$, so $x-(-b/a)$ is a uniformiser there. Hence $\phi_1$ is totally ramified, with ramification index $4$, at the points at infinity. If $\phi_1$ factored as $\psi\circ\phi'$ with $\psi\colon E'\to E$ an isogeny of degree $m>1$, then $\psi$ would be \'etale (as $m\mid 4$ is prime to $p$), so the ramification indices of $\phi_1$ would equal those of $\phi'$, which are at most $\deg\phi'=4/m<4$, a contradiction. As $\phi_2=\phi_1\circ\tau$, the same holds for $\phi_2$. Thus neither $\phi_1$ nor $\phi_2$ has an unramified subcover, so $u_1$ and $u_2$ are injective by \cite[Proposition 11.4.3]{BirkenhakeLange2004}, the proof of which applies in characteristic coprime to $\deg\phi_i =4$. By injectivity, we have
    \[\ker(u) = \{(P,Q)\in E[2]^2 : u_1(P)=u_2(Q)\}.\]
    Writing $e_1, e_2, e_3\in k$ for the roots of $f$ and setting $T_i=(e_i,0)$, it then suffices to show that $u_1(T_i)\neq u_2(T_j)$ for all $i,j\in\{1,2,3\}$.

    As $\divi(x-e_i)=2[T_i]-2[\Oc]$, we have $\divi(x_l-e_i)=2\phi_l^*([T_i]-[\Oc])$ on $C$ for $l=1,2$, where $x_l=x\circ\phi_l=x_l(t)$. Therefore, $u_1(T_i)=u_2(T_j)$ if and only if $D=\phi_1^*([T_i]-[\Oc])-\phi_2^*([T_j]-[\Oc])$ is principal. If $D=\divi(s)$, then $s^2$ and $(x_1-e_i)/(x_2-e_j)$ differ by a square in $k$. Conversely, if $(x_1-e_i)/(x_2-e_j)=s^2$, then $2\divi(s)=2D$, i.e.\ $D=\divi(s)$. Hence $u_1(T_i)=u_2(T_j)$ if and only if
    \[ r_{ij}=(x_1-e_i)(x_2-e_j) \]
    is a square in $k(C)$. Note that an element $r\in k(t)^\times$ is a square in $k(C)=k(t)(w)$, where $w$ satisfies $w^2=g$, if and only if either $r$ or $rg$ is a square in $k(t)$.

    For $i=1,2,3$, write
    \[ n_i(t)=(b+ae_i)t^4+(b+ae_i)t^2+b, \qquad m_i(t)=t^4n_i(t^{-1})=bt^4+(b+ae_i)t^2+(b+ae_i), \]
    so that
    \[ x_1(t)-e_i=-\frac{n_i(t)}{at^2h(t)}, \qquad x_2(t)-e_i=-\frac{m_i(t)}{ah(t)}. \]
    We have $e_1+e_2+e_3=0$, $e_1e_2+e_1e_3+e_2e_3=a$, $e_1e_2e_3=-b$ and $N(t)-t^2h(t)=1$, so expanding the product gives $n_1n_2n_3=b\bigl(b^2N^3+a^3t^4h^2\bigr)$ and hence
    \[ g(t)=-a\,h(t)\,n_1(t)n_2(t)n_3(t)=-a\,h(t)\,m_1(t)m_2(t)m_3(t), \]
    where the second equality follows from applying $g(t^{-1})=t^{-14}g(t)$. By the proof of Lemma~\ref{lem:mestre_curve}, the reduction of $g$ modulo $p$ is square-free, so $h$, $n_i$ and $m_j$ are square-free, and $h$ is coprime to each $n_i$ and $m_j$.

    As classes in $k(t)^\times/k(t)^{\times2}$, we have $r_{ij}=n_im_j/(at\,h)^2=n_im_j$ and
    \[ r_{ij}g = h\,n_im_j\,m_1m_2m_3 = h\,n_i\prod_{l\neq j}m_l. \]
    It follows that $r_{ij}g$ is not a square in $k(t)$. Moreover, if $r_{ij}$ were a square, then we would have $n_i=\lambda m_j$ for some $\lambda\in k^\times$. This would give $\lambda b=b+ae_i=\lambda(b+ae_j)$, so $ae_j=0$. As $p\nmid a$, this gives $e_j=0$ and $b=-e_1e_2e_3=0$, contradicting $p\nmid b$. Therefore $u_1(T_i)\neq u_2(T_j)$, as required.
\end{proof}

We are now ready to prove Theorem~\ref{thm:main}.

\begin{corollary}\label{cor:main}
    Let $E/\QQ$ be a non-CM elliptic curve. Then $\Kum(E\times E)(\QQ)$ is dense in $\Kum(E\times E)(\QQ_p)$ for all sufficiently large primes $p$.
\end{corollary}

\begin{proof}
    Since $E$ is non-CM, we have $ab\ne0$ and so the constructions of this subsection apply. By Lemmas \ref{lem:mestre_curve}, \ref{lem:mestre_quotients} and \ref{lem:mestre_H2}, the curve $C$ satisfies (H0)--(H3), and Theorem~\ref{thm:conditional_construction} therefore gives density at all sufficiently large primes $p$.
\end{proof}

\subsection{Counting dense twists}\label{subsec:counting_dense_twists}

Further, with the same set-up as in  \S\ref{subsec:mestre-construction}, we use the work of Stewart and Top \cite{StewartTop1995} to quantify the number of square-free $D$ below a given bound for which $E_D(\QQ)$ is dense in $E_D(\QQ_p)$. 

\begin{corollary}\label{cor:counting_dense_twists}
    Let $E/\QQ$ be a non-CM elliptic curve. For every sufficiently large prime $p$, we have
    \begin{equation*}
        \#\left\{
        D\in\ZZ:
        \begin{array}{l}
        D\text{ is square-free},\quad 0<|D|<T,\\
        \rank{}E_D(\QQ)\ge2,\\
        E_D(\QQ)\text{ is dense in }E_D(\QQ_p)
        \end{array}
        \right\}
        \gg_{E,p}\frac{T^{1/7}}{(\log T)^2}.
    \end{equation*}
\end{corollary}

\begin{proof}
    It is shown in the proof of \cite[Theorem 3]{StewartTop1995} that $E_{g(t)}(\QQ(t))$ has rank at least $2$ and in \cite[Lemma 1]{StewartTop1995} that there is a finite set $\Sigma\subset\QQ$ such that $\rank{}E_{g(s)}(\QQ)\ge2$ for all $s\in\QQ\setminus\Sigma$. Moreover, the proofs of Theorem~\ref{thm:simultaneous_spanning_non_CM} and Proposition~\ref{prop:lifting-unram-twists} give $s_0\in\ZZ$ such that $E_{g(s)}(\QQ)$ is dense in $E_{g(s)}(\QQ_p)$ for every $s\equiv s_0\pmod{p^2}$. In fact, this holds for every $s\in\QQ\cap\ZZ_p$ with $s\equiv s_0\pmod{p^2}$.

    Writing $F(X,Y)=Y^{14}g(X/Y)$, which is a binary form of degree $14$ and with non-zero discriminant and applying \cite[Theorem 2]{StewartTop1995} with $k=2$, $M=p^2$, $A=s_0$ and $B=1$ shows that there are $\gg_{E,p}T^{1/7}/(\log T)^2$ square-free integers $D$ with $|D|<T$ for which there exist integers $u\equiv s_0$, $v\equiv1\pmod{p^2}$ and $z\ne0$ with $F(u,v)=Dz^2$. For each such $D$, for $s=u/v\in\QQ\cap\ZZ_p$, we have $s\equiv s_0\pmod{p^2}$ and $D=g(s)\,(v^7/z)^2$. Therefore, $E_D\cong E_{g(s)}$ over $\QQ$ and $E_D(\QQ)$ is dense in $E_D(\QQ_p)$. If $s\notin\Sigma$, then $\rank{}E_D(\QQ)\ge2$ and this restriction excludes only $\#\Sigma$ values of $D$.
\end{proof}

\subsection{Proof of Theorem~\ref{thm:simultaneous}}\label{subsec:simultaneous}
We retain the same notation as above, although we now assume that $E(\QQ)[2]=\{\Oc\}$. The idea is to choose $S$ so that, outside a fixed finite set of primes $\Lambda_E$, the orders of $E_d(\FF_p)$ at distinct primes of $S$ are coprime. At the primes in $\Lambda_E$, we instead prescribe the components of $\phi_1(s,1)$ and $\phi_2(s,1)$ exactly, using Proposition~\ref{prop:congruence_generation}. The conclusion will then follow from Proposition~\ref{prop:Pannekoek_reduction}.

Fix a $\widehat{\ZZ}$-basis for the adelic Tate module of $E$ and let $\G_E\le\GL_2(\widehat{\ZZ})$ be the corresponding image of Galois. By Serre's open image theorem (see \cite{Serre1972}), which applies because $E$ is non-CM, we may fix an integer $N_E$ with $4\mid N_E$ such that $\G_E$ contains the kernel of reduction modulo $N_E$. Let $\Lambda_E$ be the set of primes dividing $N_E$, so that
\[ \G_E\cong \G_{E,N_E}\times\prod_{\ell\notin \Lambda_E}\GL_2(\ZZ_\ell), \qquad \G_{E,N_E} = \im(\G_E \to \prod_{\ell\in\Lambda_E} \GL_2(\ZZ_\ell)).\]
For a prime $p\notin \Lambda_E$ of good reduction, we write $\Fr_p\in\G_E$ for the image of a lift of a Frobenius element thereat. The trace of the $\ell$-component of $\Fr_p$ is then $a_p=p+1-\#E(\FF_p)$ for any $\ell\ne p$, and we write $N_p^\pm=p+1\mp a_p$, so that $\#E_d(\FF_p)\in\{N_p^+,N_p^-\}$ for every $d\in\FF_p^\times$.

\begin{lemma}\label{lem:p0-choice}
    Let $\ell_0\notin \Lambda_E$ be a prime. There exist integers $k_\ell\ge0$, for $\ell\in\Lambda_E$, and infinitely many primes $p\nmid N_E$ of good reduction for $E$ for which the following properties hold:
    \begin{enumerate}
        \item[(i)] We have $p\equiv1\pmod4$ and $\Fr_p$ acts on $E[2]$ with order $3$;
        \item[(ii)] For every $\ell\in\Lambda_E$, we have $v_\ell(N_p^+N_p^-)=k_\ell$;
        \item[(iii)] We have $a_p\equiv0\pmod{\ell_0}$.
    \end{enumerate}
    Note that, in particular, (i) implies that $E_d(\FF_p)[2]=\{\Oc\}$ for $d\in\FF_p^\times$.
\end{lemma}

\begin{proof}
    We write $K=\QQ(E[2])$ and view $\Gal(K/\QQ)$ as a subgroup of $S_3$ via its action on $E[2]\setminus\{\Oc\}$. By the assumption of trivial rational $2$-torsion, this subgroup is either $A_3\cong C_3$ or all of $S_3$, so we may fix an element $\sigma$ of order $3$. 
    
    The field $K\cap\QQ(i)$ is either $\QQ$ or $\QQ(i)$, with the latter occurring when this is the fixed field of $A_3$. In either case, we may choose an element $\tau\in\Gal(K(i)/\QQ)$ whose restriction to $K$ is $\sigma$ and whose restriction to $\QQ(i)$ is trivial. The Weil pairing guarantees that $K(i)\subseteq\QQ(E[4])$, so we may choose an element $\gamma\in\G_E$ which acts on $K(i)$ as $\tau$ and whose $\ell_0$-component reduces to $J=\left(\begin{smallmatrix}0&-1\\1&0\end{smallmatrix}\right)$ modulo $\ell_0$, using that $4\mid N_E$ and that $\ell_0\notin \Lambda_E$. Moreover, scaling $\gamma$ by $\lambda\in\widehat{\ZZ}^\times$ with $\lambda\equiv1\pmod{\ell_0N_E}$ does not change its image modulo $\ell_0N_E$ and so we may further assume that, for each $\ell\in\Lambda_E$, the component $\gamma_\ell$ has no eigenvalue equal to $\pm1$. Equivalently, we may assume $\det(1\pm\gamma_\ell)\ne0$.

    Writing $k_\ell=v_\ell(\det(1-\gamma_\ell)\det(1+\gamma_\ell))$ for $\ell\in\Lambda_E$ and $M=\ell_0N_E\prod_{\ell\in\Lambda_E}\ell^{k_\ell+1}$, the Chebotarev density theorem gives infinitely many primes $p\nmid M$ of good reduction such that $\Fr_p$ is congruent modulo $M$ to a conjugate of $\gamma$. We claim that each such $p$ has the required properties.

    For (i), $\Fr_p$ acts on $K(i)$ as a conjugate of $\tau$ because $4\mid M$. Therefore, $p$ splits in $\QQ(i)$, so $p\equiv1\pmod4$, and $\Fr_p$ acts on $E[2]$ as a conjugate of $\sigma$, so with order $3$. For (ii), for each $\ell\in\Lambda_E$, we have $N_p^\pm=\det(1\mp\Fr_{p,\ell})\equiv\det(1\mp\gamma_\ell)\pmod{\ell^{k_\ell+1}}$ and $v_\ell(\det(1\mp\gamma_\ell))\le k_\ell$, so $v_\ell(N_p^\pm)=v_\ell(\det(1\mp\gamma_\ell))$. Finally, for (iii), $a_p\equiv\tr{}J\equiv 0\pmod{\ell_0}$.
\end{proof}

We now construct our infinite set $S$ of primes by choosing a prime $p_0$ as guaranteed by Lemma~\ref{lem:p0-choice} and successively enlarging $S_0=\{p_0\}$ to construct an increasing sequence
\[ S_0 \subset S_1 \subset S_2 \subset \cdots \subset S_n \subset \cdots \]
of sets of primes, the set $S$ then being $\cup_n S_n$. We first fix some notation.

\begin{notation}\label{not:Galois_fixed_data}
    Fix a prime $\ell_0\nmid N_E$ and integers $k_\ell$, for $\ell\in\Lambda_E$, as in Lemma~\ref{lem:p0-choice}, and set
    \[ \kappa_E=\prod_{\ell\in\Lambda_E}\ell^{k_\ell},\qquad N'=N_E\prod_{\ell\in\Lambda_E}\ell^{k_\ell+1}. \]
    Fix $P_0\ge7$ such that every prime $p>P_0$ satisfies $p\nmid2abN_E(4a^3+27b^2)$ and such that Proposition~\ref{prop:congruence_generation}, with $\Lambda=\Lambda_E$ and $\kappa=\kappa_E$, gives $\#\C^R_n>2g_C-2$. Then fix a prime $p_0>P_0$ as in Lemma~\ref{lem:p0-choice}, and let $\gamma_*\in\G_{E,N_E}$ be the projection of $\Fr_{p_0}$, so that $\det(1\mp\gamma_{*,\ell})=N_{p_0}^\pm$ for $\ell\in\Lambda_E$. For a prime $p$ of good reduction, we write $\Pi_p=pN_p^+N_p^-$.
\end{notation}

\begin{lemma}\label{lem:choice_of_S}
    There is an infinite set of primes $S$ such that each $p\in S$ satisfies
    \begin{enumerate}
        \item[(S1)] $p>P_0$, $p\equiv1\pmod 4$ and $E(\FF_p)[2]=\{\Oc\}$;
        \item[(S2)] the $\Lambda_E$-primary part of $E_d(\FF_p)$ has order at most $\kappa_E$ for every $d\in\FF_p^\times$;
        \item[(S3)] $p\nmid N_p^+N_p^-$,
    \end{enumerate}
    and such that, for all distinct $q,r\in S$, every prime dividing $\gcd(\Pi_q,\Pi_r)$ lies in $\Lambda_E$.
\end{lemma}

\begin{proof}
    The prime $p_0$ as chosen above clearly satisfies (S1) and (S2). For (S3), note that $a_{p_0}\equiv0\pmod{\ell_0}$ ensures that $a_{p_0}\ne\pm1$, in which case the Hasse bound again precludes the possibilities $p_0\mid N_{p_0}^+$ and $p_0\mid N_{p_0}^-$.

    We now go by induction, assuming that we have constructed some finite set $S_n$ with the claimed properties. We write $\Sigma_n$ for the set containing $\ell_0$ and those primes $\ell\notin\Lambda_E$ dividing $\prod_{q\in S_n}\Pi_q$, also setting $M_n=N'\prod_{\ell\in\Sigma_n}\ell$. We may choose $\gamma_n\in\G_E$ with $N_E$-component $\gamma_*$ and with $\ell$-component congruent to $J=\left(\begin{smallmatrix}0&-1\\1&0\end{smallmatrix}\right)$ modulo $\ell$ for each $\ell\in\Sigma_n$. The Chebotarev density theorem then gives a prime $p\nmid M_n$ of good reduction, larger than $P_0$ and such that $\Fr_p$ is congruent to a conjugate of $\gamma_n$ modulo $M_n$. As each $q\in S_n$ lies in $\Sigma_n$, and hence divides $M_n$, we have $p\notin S_n$ and so set $S_{n+1}=S_n\cup\{p\}$.
    
    It follows from the fact that $4\mid N'$ that $\Fr_p$ acts on $E[2]$ as a conjugate of $\Fr_{p_0}$ and that $p=\det\Fr_p\equiv p_0\equiv1\pmod4$, giving (S1). For $\ell\in\Lambda_E$, we have $N_p^\pm\equiv\det(1\mp\gamma_{*,\ell})=N_{p_0}^\pm\pmod{\ell^{k_\ell+1}}$ and $v_\ell(N_{p_0}^\pm)\le k_\ell$, so $v_\ell(N_p^\pm)=v_\ell(N_{p_0}^\pm)$. Then (S2) follows as for $p_0$. For each $\ell\in\Sigma_n$, we have $a_p\equiv\tr J=0\pmod{\ell}$ and $p\equiv\det J=1\pmod\ell$, so $N_p^\pm\equiv2\pmod\ell$. As for the case of $p_0$, taking $\ell=\ell_0$ gives (S3).
    
    As each $\ell\in\Sigma_n$ is odd with $\ell\ne p$, it follows from $N_p^\pm \equiv 2\pmod{\ell}$ that $\ell\nmid\Pi_p$. Every prime $\ell\notin\Lambda_E$ dividing $\Pi_q$ for some $q\in S_n$ lies in $\Sigma_n$, so every prime dividing $\gcd(\Pi_p,\Pi_q)$ lies in $\Lambda_E$.

    We have shown that an increasing sequence $(S_n)_n$ can be constructed as described above, so, finally, we set $S=\bigcup_nS_n$. That any two distinct $q,r\in S$ lie in a common $S_n$ gives the last condition.
\end{proof}

We now fix a choice of $S$ as in Lemma~\ref{lem:choice_of_S}.

\begin{corollary}\label{cor:simultaneous}
    Let $E/\QQ$ be a non-CM elliptic curve with $E(\QQ)[2]=\{\Oc\}$. Then there exists an infinite set of primes $S$ such that $\Kum(E\times E)(\QQ)$ is dense in $\prod_{p\in S}\Kum(E\times E)(\QQ_p)$ with respect to the product topology.
\end{corollary}
\begin{proof}
    Let $S'\subset S$ be finite. It suffices to show density in $\prod_{p\in S'}\Kum(E\times E)(\QQ_p)$ for $S'$, as our choice is arbitrary.
    
    Fix $(d_p)_{p\in S'}\in\prod_{p\in S'}\QQ_p^\times$ with $v_p(d_p)\in\{0,1\}$ and choose $T=(T_p)_{p\in S'}$, $U=(U_p)_{p\in S'}$ in $A:=\prod_{p\in S'}E_{d_p}(\QQ_p)$. For $p\in S'$ with $v_p(d_p)=0$, write $G_p=E_{\overline{d}_p}(\FF_p)$. We will verify the existence of $D\in\QQ^\times$ as in the hypotheses of Proposition~\ref{prop:Pannekoek_reduction}.
    
    We first deal with the unramified classes corresponding to $v_p(d_p)=0$. In this case, $\#G_p\in\{N_p^+,N_p^-\}$ so we have $p\nmid\#G_p$ by (S3) and $\#(G_p)_{\Lambda_E}\le\kappa_E$ by (S2). We write $R_p$ for the point $(\pr_{\Lambda_E}(\red_pT_p),\pr_{\Lambda_E}(\red_pU_p))\in (G_p)_{\Lambda_E}^2$ and $n_p$ for the product of primes dividing $\#G_p$ that do not lie in $\Lambda_E$.
    
    By our choice of $P_0$, the set $\C^{R_p}_{n_p}$ contains a point $c_p=(t_p,w_p)$ at which $\phi_1$ is unramified, as in the proof of Theorem~\ref{thm:conditional_construction}. Proposition~\ref{prop:lifting-unram-twists}, with $d=\overline{d}_p$, $d'=d_p$ and $\overline{c}=c_p$, gives a class $s_p$ modulo $p^2$ such that $D=g(s)$ satisfies $D/d_p\in\QQ_p^{\times2}$ and, choosing $\sqrt{D/d_p}\equiv w_p\pmod p$, the image under $\psi_p$ of $[\#E_{\overline{d}_p}(\FF_p)]\phi_1(s,1)$ topologically generates $E_{d_p}^1(\QQ_p)$, provided $s\equiv s_p\pmod{p^2}$. Moreover, $\red_p(\psi_p(\phi_1(s,1)))$ and $\red_p(\psi_p(\phi_2(s,1)))$ span $G_p/\ell G_p$ for every prime $\ell\mid\#G_p$ with $\ell\notin\Lambda_E$, and have the same $\Lambda_E$-primary components as $\red_pT_p$ and $\red_pU_p$, respectively.

    If instead $v_p(d_p)=1$, then, by (S1), Hensel's lemma gives $\iota_p\in\ZZ_p$ with $h(\iota_p)=0$. As the reduction of $g$ modulo $p$ is square-free and divisible by the reduction of $h$, we have $g'(\iota_p)\in\ZZ_p^\times$ and $g(\iota_p+pu)\equiv pg'(\iota_p)u\pmod{p^2}$ for $u\in\ZZ_p$. We choose $u_p\in\ZZ$ such that $g'(\iota_p)u_p\cdot p/d_p$ is a non-zero square modulo $p$ and let $s_p$ be the class of $\iota_p+pu_p$ modulo $p^2$. For any choice $s\equiv s_p\pmod{p^2}$, again setting $D=g(s)$, Hensel's lemma gives $v_p(D)=1$ and $D/d_p\in\QQ_p^{\times2}$.

    In this case we have $E_D(\QQ_p)[2]=E(\QQ_p)[2]=\{\Oc\}$ by (S1), so $E_D(\QQ_p)\cong\ZZ_p$ by Lemma~\ref{lem:ramified-twist-decomp}. Thus $E_D^0(\QQ_p)=E_D(\QQ_p)$, as its index divides $4$, and $E_D^1(\QQ_p)$ is the unique subgroup of index $p$ (see \cite[Propositions III.2.5 and VII.2.1]{Silverman2009}). If we show $\phi_1(s,1)\notin E_D^1(\QQ_p)$, then $\phi_1(s,1)$ topologically generates $E_D(\QQ_p)$, so $\psi_p(\phi_1(s,1))$ topologically generates $E_{d_p}(\QQ_p)$. Since $s\equiv\iota_p\pmod p$, we have $v_p(s)=0$ and $N(s)\equiv1\pmod p$, so $b^2N(s)^3+a^3s^4h(s)^2$ is a unit and $v_p(h(s))=v_p(D)=1$. By Lemma~\ref{lem:mestre_quotients}, $(\xi,\eta):=\phi_1(s,1)$ then satisfies $v_p(\xi)=-1$ and $v_p(\eta)=-2$. Therefore, the point $(D\xi,D^2\eta)$ on the model $E_D\colon y^2 = x^3 + aD^2x + bD^3$ has unit coordinates, so does not lie in $E^1_D(\QQ_p)$.

    We now fix, by the Chinese remainder theorem, an integer $s$ with $s\equiv s_p\pmod{p^2}$ for every $p\in S'$ and set $D=g(s)$, $P_i=\phi_i(s,1)\in E_D(\QQ)$ and $x_i=(\psi_p(P_i))_{p\in S'}\in A$. By Proposition~\ref{prop:Pannekoek_reduction}, it suffices to show that $T$ and $U$ lie in the closure of $\langle x_1,x_2\rangle$.

    The group $A$ is profinite abelian, and so splits as a product over its $\ell$-primary components, which we denote by $A_{(\ell)}$. We also write $x_{(\ell)}$ for the $\ell$-primary component of $x\in A$. By Lemma~\ref{lem:unramified-twist-splitting}, the $p$-primary component of $E_{d_p}(\QQ_p)$ is $E_{d_p}^1(\QQ_p)$ if $v_p(d_p)=0$, else it is $E_{d_p}(\QQ_p)\cong\ZZ_p$ by Lemma~\ref{lem:ramified-twist-decomp}. For $\ell\ne p$, its $\ell$-primary component is identified with $G_p[\ell^\infty]$ via $\red_p$ if $v_p(d_p)=0$ and is trivial otherwise. By Lemma~\ref{lem:choice_of_S}, a prime $\ell\notin\Lambda_E$ divides $\#G_p$ for at most one $p\in S'$, and none if $\ell\in S'$.

    If $\ell\in S'$, then $A_{(\ell)}$ is the $\ell$-primary component of $E_{d_\ell}(\QQ_\ell)$, which is generated by $x_{1,(\ell)}$ by the above, as $\#G_\ell\in\ZZ_\ell^\times$ when $v_\ell(d_\ell)=0$. If $\ell\notin S'\cup\Lambda_E$, then $A_{(\ell)}$ is either trivial or identified with $G_p[\ell^\infty]$ for a single $p$, while $x_{1,(\ell)}$, $x_{2,(\ell)}$ span $A_{(\ell)}/\ell A_{(\ell)}$ and so generate $A_{(\ell)}$. If $\ell\in\Lambda_E$, then $x_{1,(\ell)}=T_{(\ell)}$ and $x_{2,(\ell)}=U_{(\ell)}$. In each case, $T_{(\ell)}$ and $U_{(\ell)}$ lie in $\ZZ_\ell x_{1,(\ell)}+\ZZ_\ell x_{2,(\ell)}$, which is the $\ell$-component of the closure of $\langle x_1, x_2\rangle$.
\end{proof}

\section{An example with complex multiplication}\label{sec:CM}

Throughout this section, we fix $E/\QQ\colon y^2=x^3-x$. As $E$ has CM by $\ZZ[i]$, Theorem~\ref{thm:simultaneous_spanning_non_CM} is not applicable (cf.\ Remark~\ref{rem:schoof's_estimate_fails_CM}). We are able, however, to compensate for this difficulty by replacing Mestre's curve with a hyperelliptic curve, due to Rubin and Silverberg, which admits three---rather than two---independent morphisms to $E$. We will further use this increased flexibility to reduce ``sufficiently large'' to an explicit, sufficiently small bound, so that we may finish by checking the remaining primes computationally.

\subsection{A curve with three independent morphisms to $E$}\label{subsec:rubin-silverberg}

Write
\[
    g(t)=6(t^{12}-33t^8-33t^4+1)=6A_0(t)A_1(t)A_{-1}(t),
\]
where
\[ A_0=t^4-6t^2+1,\qquad A_1=t^4+1,\qquad A_{-1}=t^4+6t^2+1, \]
and let $C/\QQ$ be the smooth projective curve with affine model $w^2=g(t)$. As in \S\ref{sec:finite_field_generation}, for a field $K$ of characteristic not $2$ and $d\in K^\times$, we write $C_d\colon dw^2=g(t)$ for the quadratic twist of $C$ by $d$.

\begin{lemma}\label{lem:rs_curve}
    The polynomial $g(t)\in\ZZ[t]$ is square-free of degree $12$, so $C$ is a hyperelliptic curve of genus $5$. In particular, $C$ satisfies \emph{(H0)}. Moreover, for every prime $p>3$, the reduction of $g$ modulo $p$ is square-free of degree $12$, so $C$ has good reduction at $p$.
\end{lemma}

\begin{proof}
    A direct calculation gives $\Disc(g)=2^{90}3^{46}$. The leading coefficient of $g$ is $6$, so both claims follow. In particular, for $p>3$ the reductions of $A_0, A_1, A_{-1}$ are square-free and pairwise coprime.
\end{proof}

\begin{lemma}\label{lem:rs_quotients}
    For every field $K$ of characteristic not $2$ or $3$ and every $d\in K^\times$, the formulas
    \[
    \phi_1(t,w)=\left(-\frac{t^4-6t^2+1}{3(t^2+1)^2},\frac{2w}{9(t^2+1)^3}\right),
    \qquad
    \phi_2(t,w)=\left(-\frac{t^4+6t^2+1}{3(t^2-1)^2},\frac{2w}{9(t^2-1)^3}\right),
    \]
    \[
    \phi_3(t,w)=\left(\frac{t^4+1}{6t^2},\frac{w}{36t^3}\right)
    \]
    define degree-$4$ morphisms $\phi_1, \phi_2, \phi_3\colon C_d\to E_d$ over $K$ satisfying $\phi_i\circ\iota=[-1]\circ\phi_i$ for $i=1,2,3$. In particular, $C$ satisfies \emph{(H1)}.
\end{lemma}

\begin{proof}
    It is shown in \cite[Theorem 4.5]{RubinSilverberg2001} that the $\phi_i$ define morphisms $C\to E$ of degree $4$. We check directly that $x(\phi_i(t,w))^3-x(\phi_i(t,w))=y(\phi_i(t,w))^2\,g(t)/w^2$ for each $i$. Then, since each $y$-coordinate is $w$ multiplied by a rational function of $t$, the same formulas define covers $C_d\to E_d$, which are easily seen to be of the same degree. Finally, the hyperelliptic involution $\iota\colon(t,w)\mapsto(t,-w)$ fixes each $x$-coordinate and negates each $y$-coordinate, giving $\phi_i\circ\iota=[-1]\circ\phi_i$.
\end{proof}

We also describe the degrees of linear combinations of these morphisms.

\begin{lemma}\label{lem:rs_degree_pairing}
    For every $d\in K^\times$ as in Lemma~\ref{lem:rs_quotients} and all integers $a_1, a_2, a_3$, we have
    \[
        \deg\!\left(a_1\phi_1+a_2\phi_2+a_3\phi_3\right)
        =4(a_1^2+a_2^2+a_3^2).
    \]
\end{lemma}

\begin{proof}
    Write $\langle\psi,\eta\rangle$ for the bilinear degree pairing on morphisms $\psi,\eta\colon C_d\to E_d$ given by
    \[
        \langle\psi,\eta\rangle
        =\frac{1}{2}\bigl(\deg(\psi+\eta)-\deg\psi-\deg\eta\bigr).
    \]
    The polynomial $g$ satisfies both $g(-t)=g(t)$ and $t^{12}g(1/t)=g(t)$, so
    \begin{equation}\label{eq:CM-automs}
        \tau(t,w)=(-t,w) \hspace{0.3cm}\text{ and }\hspace{0.3cm}
        \sigma(t,w)=(t^{-1},wt^{-6})
    \end{equation}
    define involutions of $C_d$. One verifies directly from the formulas in Lemma~\ref{lem:rs_quotients} that
    \[
        (\phi_1\circ\tau,\phi_2\circ\tau,\phi_3\circ\tau)=(\phi_1,\phi_2,-\phi_3),
        \qquad
        (\phi_1\circ\sigma,\phi_2\circ\sigma,\phi_3\circ\sigma)=(\phi_1,-\phi_2,\phi_3).
    \]
    Since composition with an automorphism preserves degree, the invariance of $\phi_1$ and $\phi_2$ under $\tau$ gives
    \[
        \langle\phi_i,\phi_3\rangle
        =\langle\phi_i\circ\tau,\phi_3\circ\tau\rangle
        =-\langle\phi_i,\phi_3\rangle,\qquad i=1,2,
    \]
    so $\langle\phi_i,\phi_3\rangle=0$. Likewise, invariance under $\sigma$ gives $\langle\phi_1,\phi_2\rangle=-\langle\phi_1,\phi_2\rangle$, and hence $\langle\phi_1,\phi_2\rangle=0$.

    By Lemma~\ref{lem:rs_quotients}, $\deg\phi_i=4$ for each $i$. Therefore, on the subgroup generated by $\phi_1, \phi_2, \phi_3$, the degree pairing is represented by the matrix $4I_3$ with respect to these generators. The claim follows from bilinearity.
\end{proof}

Unfortunately, in addition to the non-CM hypothesis failing for $E$, hypothesis (H3) fails for any choice of pair from the maps above.

\begin{lemma}\label{lem:rs_H2}
    Let $p>3$ be a prime and let $i,j\in\{1,2,3\}$ be distinct. Then the homomorphism $v=(\phi_{i,*},\phi_{j,*})\colon\Jac(C)\to E^2$ over $\FF_p$ is surjective, and the component group of its kernel over $\overline{\FF}_p$ is isomorphic to $(\ZZ/2\ZZ)^2$. In particular, $C$ satisfies \emph{(H2)}.
\end{lemma}

\begin{proof}
    We again base-change everything to $k=\overline{\FF}_p$. As in the proof of Lemma~\ref{lem:mestre_H2}, we write $u=u_i+u_j\colon E^2\to J$. Arguing as in that proof, with $\rho=\sigma$ if $\{i,j\}=\{1,2\}$ and $\rho=\tau$ otherwise (as in \eqref{eq:CM-automs}), shows that $u_i(2P)=u_j(2Q)=0$ for every $(P,Q)\in\ker(u)$. The norm identity $\phi_{l,*}\circ u_l=[4]$ gives $\ker(u_l)\subseteq E[4]$ so, using that $p$ is odd, $\ker(u_l)$ is a finite \'etale $2$-group for each $l\in\{i,j\}$. Writing $T_e=(e,0)$ for $e\in\{0,1,-1\}$, we have again $u_l(T_e)=0$ if and only if $x(\phi_l)-e$ is a square in $k(C)$, and $(T_e,T_{e'})\in\ker(u)$ if and only if $(x(\phi_i)-e)(x(\phi_j)-e')$ is a square in $k(C)$.

    By Lemma~\ref{lem:rs_quotients}, for each $l$, the functions $x(\phi_l)$, $x(\phi_l)-1$ and $x(\phi_l)+1$ are a reordering of $A_0$, $A_1$ and $A_{-1}$, up to scaling in $k^\times k(t)^{\times2}$. Moreover, as $g\sim A_0A_1A_{-1}$ and neither $A_e$ nor $A_eg$ is a square in $k(t)$, we have that any choice of two of the $A_e$ generate a fixed subgroup $(\ZZ/2\ZZ)^2 \le k(C)^\times/k(C)^{\times2}$. Therefore, each map $T_e\mapsto[x(\phi_l)-e]$ is a bijection from $E[2]\setminus\{\Oc\}$ onto the $A_e$. The kernels of $u_i$ and $u_j$ are then $2$-groups which intersect $E[2]$ only at the identity, so we have that these maps are injective. Hence $\ker(u)\subseteq E[2]^2$, and $\ker(u)$ is the graph of a bijection $E[2]\to E[2]$, so is isomorphic to $(\ZZ/2\ZZ)^2$.

    Finally, $u$ factors through an isogeny $E^2\to J'=u(E^2)\subseteq J$ with kernel $\ker(u)$. Dualising as in Lemma~\ref{lem:mestre_H2} shows that $v=u^\vee$ is surjective, and that $\ker(v)$ is an extension of the Cartier dual of $\ker(u)\cong(\ZZ/2\ZZ)^2$ by the connected group $(J/J')^\vee$.
\end{proof}

In light of this failure, we detail what can be recovered in this setting from the results of \S\S\ref{sec:finite_field_generation}--\ref{sec:solving_finite_field_generation}, the key point being that $\ker(u)\subset E[2]^2$ only affects the case $\ell=2$, while the non-CM hypothesis was only needed to deal with the largest prime.

\begin{proposition}\label{prop:rs_odd_spanning}
    Fix distinct $i,j\in\{1,2,3\}$ and apply the notation of \S\S\ref{sec:finite_field_generation}--\ref{sec:solving_finite_field_generation} with the pair $(\phi_i,\phi_j)$ in place of $(\phi_1,\phi_2)$. Let $n^{\mathrm{odd}}$ denote the product of the odd primes dividing $\#G$. Set $y=\frac{1}{16}\log p$ and write $q^*=\max\Pc_2$ if $\max\Pc_2\ge y$, and $q^*=1$ otherwise. Let $n'$ denote the product of the odd primes dividing $\#G$ other than $q^*$. Then, for all sufficiently large primes $p$ and all $d\in\FF_p^\times$, the following hold:
    \begin{enumerate}
        \item[(i)] For every odd positive square-free divisor $n$ of $\#G$, we have $\#\A_n=T(n)+O(B(n))$, with absolute implied constant;
        \item[(ii)] $\#\A_{n'}\gg p/\log\log p$;
        \item[(iii)] There is an absolute constant $c_0>0$ such that, if every $q\in\Pc_2$ satisfies $q\le c_0\sqrt{p}/\log\log p$, then $\#\A_{n^{\mathrm{odd}}}\gg p/\log\log p$. In particular, there then exists $t\in\A$ for which $\phi_i(c_t)$ and $\phi_j(c_t)$ generate a subgroup of $G$ of $2$-power index.
    \end{enumerate}
\end{proposition}

\begin{proof}
    For $p>7$, hypotheses (H0)--(H2) hold for the pair $(\phi_i,\phi_j)$ by Lemmas \ref{lem:rs_curve}, \ref{lem:rs_quotients} and \ref{lem:rs_H2}, so \S\S\ref{sec:finite_field_generation}--\ref{sec:simultaneous_spanning} apply with $K/K^0\cong(\ZZ/2\ZZ)^2$. Moreover, $p\nmid\#G$ since $2\mid\#G$. Note that the non-CM hypothesis is used in \S\ref{sec:solving_finite_field_generation} only through Lemma~\ref{lem:bound_two_dimensional_primes}.

    Part (i) is Proposition~\ref{prop:mixed_simultaneous_spanning} with $\Lambda=\varnothing$ and $U=G[2^\infty]$, which applies by Lemma~\ref{lem:rs_H2}. Part (ii) follows from the proofs of Proposition~\ref{prop:small_prime_spanning} and Proposition~\ref{prop:all_but_largest_prime}, with $n_y$ replaced by its odd part $n_y'$ and with $k=\prod_{q\in\Pc_2,\,y\le q<q^*}q$, so that $n'=n_y'k$. Part (iii) follows as in the proof of Theorem~\ref{thm:simultaneous_spanning_non_CM}, with the assumed bound on $q$ in place of Lemma~\ref{lem:bound_two_dimensional_primes}.
\end{proof}

\begin{remark}\label{rem:CM_large_p}
    To deduce the analogue of Corollary~\ref{cor:main} for $E$, it remains to handle the primes $2$ and $q^*$. For the former, this can be done via a $2$-descent, similarly to Lemma~\ref{lem:CM_two_descent} below. For the latter, the third morphism makes failure at $q^*$ sufficiently rare. We omit the full arguments, instead arguing more explicitly below in order to extract an effective statement.
\end{remark}

\subsection{Explicit bounds and finite verification}\label{subsec:CM_effective}

We first note that, analogously to \cite[Theorem~3.4]{Pannekoek2013}, if $p\equiv 3\pmod{4}$ and $p>7$, then the ramified twists needed to apply Theorem~\ref{thm:Pannekoek} are handled by Proposition~\ref{prop:ramified-twists}, whilst, for an unramified twist $d$ we have $\#G=p+1$, so that $E_d(\QQ_p)/E_d[2]$ is procyclic. In this case, Lemma~\ref{lem:procyclic-twists} applies and so it remains only to deal with the primes $p=2,3,5,7$ and $p>7$ with $p\equiv1\pmod{4}$.

We next treat the cases $p>7$ with $p\equiv1\pmod{4}$. For fixed $d\in\FF_p^\times$, we will write $\Pc_2^{\mathrm{odd}}$ for the set of odd primes $q$ with $\dim V_q=2$. We now write $q_*$ for the largest prime of $\Pc_2^\mathrm{odd}$, if it exists. Note that, unlike for $q^*$ above, we do not ask that $q_*$ be above any lower threshold. We first treat the case $q=2$ by explicit descent.

\begin{lemma}\label{lem:CM_two_descent}
    Consider $t\in\A$ with $t(t^4-1)g(t)\neq0$ and write $\alpha$, $\beta$, $\gamma$ for the classes of $-dA_0(t)/3$, $-dA_{-1}(t)/3$, $-2$ in $\FF_p^\times/\FF_p^{\times2}\cong\FF_2$, respectively. The images of $\phi_1(c_t), \phi_2(c_t), \phi_3(c_t)$ in $G/2G\cong\FF_2^2$ are then
    \[
       (\alpha,\gamma+\alpha+\beta),\quad
       (\beta,\gamma+\alpha+\beta),\quad
       (\alpha+\beta,\gamma+\alpha),
    \]
    respectively. In particular, there is at most one value $(\alpha,\beta)\in\FF_2^2$ for which $\phi_1(c_t), \phi_2(c_t), \phi_3(c_t)$ and $E_d[2]$ do not together span $G/2G$.
\end{lemma}

\begin{proof}
    As in \cite[Proposition X.1.4]{Silverman2009}, there is an isomorphism $G/2G\to\FF_2^2$ sending a non-$2$-torsion point $(x,y)$ to $(dx,d(x-1))$. A direct computation shows
    \[ x(\phi_1)=-\frac{A_{0}}{3(t^2+1)^2},\qquad x(\phi_1)-1=-\frac{4A_1}{3(t^2+1)^2},\qquad x(\phi_1)+1=\frac{2A_{-1}}{3(t^2+1)^2}, \]
    \[ x(\phi_2)=-\frac{A_{-1}}{3(t^2-1)^2},\qquad x(\phi_2)-1=-\frac{4A_1}{3(t^2-1)^2},\qquad x(\phi_3)=\frac{A_1}{6t^2},\qquad x(\phi_3)-1=\frac{A_0}{6t^2}. \]
    As $g(t)\ne0$, none of the $\phi_i(c_t)$ is $2$-torsion. The equation $dw^2=g(t)$ gives $dA_0(t)A_1(t)A_{-1}(t)=6$ in $\FF_p^\times/\FF_p^{\times2}$, so that $-dA_1(t)/3=\gamma+\alpha+\beta$. The claimed images follow.

    If $p\equiv1\pmod8$, then $\gamma=0$, and the three images span $G/2G$ unless $\alpha=\beta=0$. If $p\equiv5\pmod8$, then $\gamma=1$. In this case, the value $(\alpha,\beta)=(0,1)$ gives images spanning $G/2G$, while each of the other three values gives images lying in distinct lines in $G/2G$. Moreover, $E_d[2]\not\subseteq2G$, else $E_d[4]$ would be rational, forcing both $d$ and $2d$ to be squares. Hence the image of $E_d[2]$ in $G/2G$ is non-zero, being either the whole space or one of these lines. If it is the whole space, then every value of $(\alpha,\beta)$ works, else it fails for at most one of the lines.
\end{proof}

We now let $W$ be the smooth projective curve with $\FF_p(W)=\FF_p(C_d)(\sqrt{A_0},\sqrt{A_{-1}})$ and, for $\delta,\delta'\in\FF_p^\times$, we write $W_{\delta,\delta'}$ for its twist with $\FF_p(W_{\delta,\delta'})=\FF_p(C_d)(\sqrt{\delta A_0},\sqrt{\delta' A_{-1}})$. Using Lemma~\ref{lem:CM_two_descent}, we will use these curves to bound the number of parameters $t\in\A$ for which $\phi_1(c_t), \phi_2(c_t), \phi_3(c_t)$ and $E_d[2]$ together fail to span $G/2G$.

\begin{lemma}\label{lem:CM_descent_cover}
    For each $\delta,\delta'\in\FF_p^\times$, there are at most $(p+1)/8+(17/4)\sqrt{p}$ parameters $t\in\A$ with $g(t)\ne0$, $A_0(t)\in \delta\FF_p^{\times2}$ and $A_{-1}(t)\in \delta'\FF_p^{\times2}$.
\end{lemma}

\begin{proof}
    It suffices to show the claim that $W$ is geometrically connected with the cover $W\to C_d$ being unramified, abelian with Galois group $(\ZZ/2\ZZ)^2$. Riemann--Hurwitz then shows that $W$ has genus $17$, while $W_{\delta,\delta'}$ is isomorphic to $W$ over $\overline{\FF}_p$ and hence is also geometrically connected of the same genus. The Hasse--Weil bound then gives $\#W_{\delta,\delta'}(\FF_p)\le p+1+34\sqrt{p}$. For the result, we divide by $8$ because each such $t$ gives two points $(t,\pm w)$ of $C_d(\FF_p)$ with $w\ne0$, each of which has four rational points above it on $W_{\delta,\delta'}$.  

    To show this claim, note that the ramification points of the hyperelliptic cover $t\colon C_d\to\PP^1$ are precisely those of the form $(t_0,0)$ for a root $t_0$ of $g$. Therefore, both $\divi(A_0)$ and $\divi(A_{-1})$ are divisible by $2$, so $W\to C_d$ is unramified. As in the proof of Lemma~\ref{lem:rs_H2}, none of $A_0$, $A_{-1}$, $A_0A_{-1}$ is a square in $\overline{\FF}_p(C_d)$, so the extension has degree $4$ over both $\FF_p(C_d)$ and $\overline{\FF}_p(C_d)$.
\end{proof}

We now turn to the primes $q\in\Pc_2^\mathrm{odd}$, bounding the number of parameters $t\in\A$ for which the three points fail to span $V_q$. To do so, we write $\B_q$ for the set of such bad parameters.

\begin{lemma}\label{lem:CM_odd_bounds}
    For a prime $p>7$ with $p\equiv1\pmod4$, fix $q\in\Pc_2^{\mathrm{odd}}$. We have
    \[
       \#\B_q\le\min\left\{\frac{(p+1)(q+1)}{2q^3}+(4+q^{-3})(q+1)\sqrt{p},\ 4q^{-1/3}\#G \right\}.
    \]
\end{lemma}

\begin{proof}
    We write $u=\sum_i\phi_i^*$ and $v=(\phi_{1,*},\phi_{2,*},\phi_{3,*})$, so that $vu=[4]$ and $\ker u$ is a $2$-group. By duality, as in Lemma~\ref{lem:rs_H2}, $v$ is surjective and the geometric component group of $\ker v$ is also a $2$-group. The proof of Lemma~\ref{lem:auxiliary_pullback_geometrically_connected}, with $E_d^3$ in place of $E_d^2$ and $\Phi=(\phi_1,\phi_2,\phi_3)$, then applies to odd-degree covers. For each of the $q+1$ lines $L\subset V_q$, the parameters $t\in\A$ with $\phi_i(c_t)\in L$ for each $i$ correspond to the $\FF_p$-points of an unramified cover of $C_d$ of degree $q^3$ and genus $4q^3+1$. By the Hasse--Weil bound, there are at most $(p+1)/(2q^3)+(4+q^{-3})\sqrt{p}$ such points. Summing over the lines, we therefore obtain
    \begin{equation}\label{eq:CM_effective_line_bound}
       \#\B_q\le\frac{(p+1)(q+1)}{2q^3}+(4+q^{-3})(q+1)\sqrt{p}.
    \end{equation}
    Alternatively, for $\mathbf{a}\in\ZZ^3$, we may set $\Phi_{\mathbf{a}}=\sum_ia_i\phi_i$ and fix an integer $m\ge2$ with $M=m^3>q$. For $t\in\B_q$, the collinear images may be written as $\lambda_ix$ for some $x\in V_q$ and $\lambda_i\in\FF_q$. By Cauchy--Schwarz, at least $M(M-q)/q$ ordered pairs of distinct $\mathbf{a},\mathbf{b}\in\{0,\ldots,m-1\}^3$ satisfy $\sum_i(a_i-b_i)\lambda_i=0$, so that $\Phi_{\mathbf{a}-\mathbf{b}}(c_t)\in qG$. Lemma~\ref{lem:rs_degree_pairing} gives $\sum_{\mathbf{a},\mathbf{b}}\deg\Phi_{\mathbf{a}-\mathbf{b}}=2M^2(m^2-1)$. Combining with the fact that $\#qG=\#G/q^2$, we obtain
    \begin{equation}\label{eq:CM_effective_relations}
       \#\B_q\le\frac{m^3(m^2-1)}{q(m^3-q)}\#G.
    \end{equation}
    Therefore, we have
    \[
       \#\B_q/\#G \le \min_{\substack{m\in\ZZ,\ m\ge2\\m^3>q}}\frac{m^3(m^2-1)}{q(m^3-q)}.
    \]
    Writing $\kappa_q$ for this minimum, it remains to show that $\kappa_q<4q^{-1/3}$. For $q\ge27$, set $m=\lceil(2q)^{1/3}\rceil$ and $c=m^3/q$. Then $c\ge2$ and $c<2(1+(2q)^{-1/3})^3\le2(1+54^{-1/3})^3<512/125$, so that
    \[
       \kappa_q\le\frac{m^5}{q(m^3-q)}=\frac{c^{5/3}}{c-1}q^{-1/3}<4q^{-1/3},
    \]
    as $c\mapsto c^{5/3}/(c-1)$ has a single critical point on $(1,\infty)$, a minimum at $c=5/2$ and is less than $4$ at both $c=2$ and $c=512/125$. For the odd primes $q<27$, the bound $\kappa_q<4q^{-1/3}$ can be verified directly.
\end{proof}

We are now ready to make our bound explicit. We first set
\[
 k=\left\lfloor\log_3\left(\frac{\#G}{4\prod_{q\in\Pc_2^{\mathrm{odd}}}q^2}\right)\right\rfloor,
\]
which gives an upper bound for the number of odd primes $r$ for which $\dim V_r=1$.

\begin{proposition}\label{prop:CM_effective_count}
    Suppose that $p>7$ and $p\equiv1\pmod4$. The number of parameters $t$ for which $\langle\phi_1(c_t), \phi_2(c_t), \phi_3(c_t), E_d[2]\rangle=G$ is at least
    \begin{equation}\label{eq:CM_effective_count}
       \frac{49}{200}(p+1)-\frac{37}{4}\sqrt{p}-12
       -\frac{81}{20}k\sqrt{p}
       -\sum_{q\in\Pc_2^{\mathrm{odd}}}
          \min\left\{\frac{81}{20}(q+1)\sqrt{p},\ 4q^{-1/3}\#G\right\},
    \end{equation}
    which is at least $1$ for $p\ge10^{10}$.
\end{proposition}

\begin{proof}
    By Lemmas \ref{lem:CM_two_descent} and \ref{lem:CM_descent_cover}, there are at most $(p+1)/8+(17/4)\sqrt{p}$ parameters $t\in\A$ such that the points do not generate $G/2G$ and $t(t^4-1)\ne0$. Discarding these parameters, those corresponding to the at most $12$ affine Weierstrass points, as well as the two points at infinity, and those for which $t(t^4-1)=0$ leaves at least $\frac{3}{8}(p+1)-\frac{37}{4}\sqrt{p}-12$ parameters for which the points generate $G/2G$.

    For primes $r$ with $\dim V_r=1$, of which there are at most $k$, the argument in the proof of Lemma~\ref{lem:CM_odd_bounds}, applied with the zero subspace of $V_r$ in place of $L$, shows that the three points fail to span $V_r$ for at most $(p+1)/(2r^3)+(4+r^{-3})\sqrt{p}$ parameters.

    For primes $q$ with $\dim V_q=2$, Lemma~\ref{lem:CM_odd_bounds} shows that the three points fail to span $V_q$ for at most
    \[
       \min\left\{\frac{(p+1)(q+1)}{2q^3}+(4+q^{-3})(q+1)\sqrt{p},\ 4q^{-1/3}\#G\right\}
    \]
    parameters.

    Now note that the sum over odd primes $q$ of $(q+1)/q^3$ is less than $13/50$, as the terms up to $997$, plus $\int_{997}^\infty(x^{-2}+x^{-3})\,dx$, total less than $0.2529$. As $1/r^3<(r+1)/r^3$, the terms involving $p+1$ above therefore total at most $\frac{13}{100}(p+1)$. Also subtracting the remaining losses given by Lemma~\ref{lem:CM_odd_bounds} for $q\in\Pc_2^{\mathrm{odd}}$, using $4+q^{-3}<81/20$, and the bound for primes $r$ with $\dim V_r=1$, gives \eqref{eq:CM_effective_count}.

    It remains to show that this quantity is at least $1$ for $p\ge 10^{10}$. To see this, note that we have $4\prod_{q\in\Pc_2^{\mathrm{odd}}}q^2\mid\#G$, so an elementary argument gives $\sum_{q\in\Pc_2^{\mathrm{odd}},\,q<q_*}q\le(\#G)^{1/4}/\sqrt{2}$. Using also $q+1\le4q/3$ and $\#G\le(\sqrt{p}+1)^2$, for $p\ge10^7$ the terms subtracted in \eqref{eq:CM_effective_count}, other than that for $q_*$, leave at least $pR(p)$ parameters, where
    \begin{equation}\label{eq:CM_effective_R}
       R(p)=\frac{49}{200}-4p^{-1/4}
          -\left(10+\frac{41}{10}\frac{\log(2p)}{\log3}\right)p^{-1/2}
          -\frac{12}{p}.
    \end{equation}
    For $p\ge10^{10}$, the $q_*$ term is at most $\frac{403}{100}p^{7/8}$, using the minimum of $\frac{81}{20}\frac{102}{101}q_*\sqrt{p}$ and $4q_*^{-1/3}\#G$ if $q_*>100$, and $\frac{81}{20}(q_*+1)\sqrt{p}\le397\sqrt{p}$ otherwise, as then $q_*\le97$. We have that $R(p)$ is increasing with $R(10^{10})>\frac{403}{100}10^{-5/4}$, giving the claim.
\end{proof}

Finally, we carry out a computational check of the primes $p=2,3,5,7$ and all those $7<p<10^{10}$ with $p\equiv1\pmod{4}$. We describe these checks below. The Magma \cite{Magma} code used is available at \cite{GithubRepo}.

\begin{theorem}\label{thm:cm_example_body}
    Let $E/\QQ$ be the elliptic curve given by $y^2=x^3-x$. Then $\Kum(E\times E)(\QQ)$ is dense in $\Kum(E\times E)(\QQ_p)$ for all primes $p$.
\end{theorem}

\begin{proof}
    For $7<p<10^{10}$ with $p\equiv1\pmod{4}$, write $p=a^2+b^2$ with $a$ odd and $b>0$ even. For $d\in\ZZ_p^\times$, write $G\cong\ZZ/n_1\ZZ\oplus\ZZ/n_2\ZZ$ with $n_1\mid n_2$. We have $G\cong\ZZ[i]/(\pm a-1+bi)$ for one choice of sign (see \cite[Theorem~1]{Lenstra1996}). We then have $\#G=p+1\mp2a$ and $n_1=\gcd(a\mp1,b)$, for which we treat both signs. If $n_1=2$, then $E_d(\QQ_p)/E_d[2]$ is procyclic and Lemma~\ref{lem:procyclic-twists} applies. For $p<10^7$, we evaluate \eqref{eq:CM_effective_count} directly, replacing $\sqrt{p}$ by $\lfloor\sqrt{p}\rfloor+1$. For $p\ge10^7$, the terms subtracted in \eqref{eq:CM_effective_count}, other than that for $q_*$, leave at least $pR(p)>3p/20$ parameters, whilst that term is at most $\min\{\frac{27}{5}q_*\sqrt{p},\,4q_*^{-1/3}\#G\}$. This is less than $3p/20$ unless $\sqrt{p}/36<q_*<20000$. 
    
    For primes $p$ and twists $d$ with $q_*$ in this range, using that $2q_*\mid n_1$, we write $\pm a=1+2hq_*$ and $b=2jq_*$, with $-18\le h\le17$ and $1\le j\le17$. Checking \eqref{eq:CM_effective_count} as above for these leaves $7150$ potential primes $p$, the largest being $5177589553$, as well as a further $2743$ below $10^7$. For each, and each $d$ with $n_1>2$, a search over $t\le25$ finds $t\in\A$ for which $\phi_1(c_t), \phi_2(c_t), \phi_3(c_t)$ and $E_d[2]$ generate $G$, except when $(p,d)=(17,1), (37,2), (41,1)$. In these remaining cases, we have $154\in d\FF_p^{\times2}$ and the points $P=(242,2904)$ and $Q=(350,5880)$ on the model $E_{154}\colon y^2= x^3-154^2x$, along with $E_{154}[2]$, generate $G$. Moreover, writing $z=-x/y$, we have $v_p(z([\#G]P))=1$ in each case, so these points topologically generate all of $E_{154}(\QQ_p)$.

    In each case using a parameter $t$, we have $t(t^4-1)g(t)\ne0$, so $\phi_1$ is unramified at $c_t$, as $\phi_1^*(dx/y)=24t(1-t^2)\,dt/w$. The proof of Proposition~\ref{prop:lifting-unram-twists} then applies with the rational $2$-torsion adjoined, producing $D$ in the square class of $d$ with $E_D(\QQ)$ dense in $E_D(\QQ_p)$. The ramified classes are all handled by the full rational $2$-torsion case of Proposition~\ref{prop:ramified-twists}, so the result follows from Theorem~\ref{thm:Pannekoek}.

    For $p=2,3,5,7$, we find that $E_d(\QQ_p)/E_d[2]$ is procyclic for each value of $d$, with the conclusion then following by the argument of Lemma~\ref{lem:procyclic-twists} and Theorem~\ref{thm:Pannekoek}. To see this for $p=3,5,7$, we use in the ramified case that the conditions of \cite[Theorem 1.1]{Pannekoek2013} hold for the model $y^2=x^3-d^2x$ of $E_d$, so that $E_d^0(\QQ_p)\cong \ZZ_p$ and we have $E_d(\QQ_p)\cong\ZZ_p\times E_d[2]$ as in Lemma~\ref{lem:ramified-twist-decomp}. In each of the unramified cases, we have $G/G[2]\cong H$ for some cyclic $H$ with $p\nmid\#H$, and the proof of Lemma~\ref{lem:unramified-twist-splitting} then gives $E_d(\QQ_p)\cong\ZZ_p\times G$. We then conclude as in Lemma~\ref{lem:procyclic-twists}.

    Finally, for $p=2$, each $E_d$ has additive reduction with Tamagawa number dividing $4$, so that $E_d(\QQ_2)$ is a pro-$2$ group. In particular, there exists a finite $2$-group $T$, necessarily containing $E_d[2]$, with $E_d(\QQ_2)\cong\ZZ_2\times T$. Labelling the roots of $x^3-d^2x$ by $e_1$, $e_2$, $e_3$, we have that the $2$-torsion point $(e_i,0)$ on $y^2 =x^3-d^2x$ is divisible by $2$ if and only if $e_i-e_j\in\QQ_2^{\times2}$ for the two values of $j\ne i$ by \cite[Proposition X.1.4]{Silverman2009}. These pairs of differences are $\{d,-d\}$, $\{d,2d\}$ and $\{-d,-2d\}$ and neither $-1$ nor $2$ lies in $\QQ_2^{\times2}$, so that $T=E_d[2]$. We then replace $E_d^1(\QQ_2)$ by the subgroup isomorphic to $\ZZ_2$ in the proof of Lemma~\ref{lem:procyclic-twists}.
\end{proof}

\appendix
\section{Abelian covers of curves and Frobenius}\label{sec:abelian_covers}

We begin by fixing the terminology for the covers used throughout.

\subsection{Abelian covers of curves over $\FF_p$}

Throughout this appendix, $p$ denotes an odd prime, and all curves are assumed to be smooth, projective and geometrically connected over $\FF_p$. All morphisms are defined over $\FF_p$. Note that here only $C$ denotes an arbitrary such curve of genus $g_C$, rather than the curve fixed in \S\ref{sec:finite_field_generation}. We shall freely use the curve--function-field correspondence, under which a non-constant morphism of curves $X\to C$ corresponds contravariantly to an inclusion of their function fields $\FF_p(C)\hookrightarrow\FF_p(X)$ (see \cite[Tag~0BY1]{StacksProject}). Under this correspondence, geometric connectedness is equivalent to $\FF_p$ being algebraically closed in the function field (see \cite[Tag~054Q]{StacksProject} and \cite[Corollary~3.2.14]{Liu2002}).

\begin{definition}
    A non-constant morphism of smooth, projective curves $\rho\colon X\to C$ will also be called a \emph{cover}. Such a morphism is automatically finite and surjective, and its degree is $\deg\rho=[\FF_p(X)\colon\FF_p(C)]$. The cover is \emph{unramified} if it is unramified at every point of $X$. It is \emph{Galois} if the extension $\FF_p(X)/\FF_p(C)$ is Galois in the field theoretic sense. In this case, its Galois group is
    \[ \Gamma_\rho:=\Gal\bigl(\FF_p(X)/\FF_p(C)\bigr). \]
    The cover is called \emph{abelian} if $\Gamma_\rho$ is an abelian group.
\end{definition}

The auxiliary covers used in \S \ref{subsec:abelian_cover} arise by pulling back separable isogenies. Recall that an isogeny is separable precisely when its kernel contains $\deg\lambda$ points. In particular, every isogeny of degree prime to $p$ is separable. We record the general construction in the following lemma.

\begin{lemma}\label{lem:pullback_isogeny}
    Let $A$ and $B$ be abelian varieties over $\FF_p$, let $\lambda\colon B\to A$ be a separable isogeny and suppose that $\ker(\lambda)\subseteq B(\FF_p)$. Let $\Phi\colon C\to A$ be a morphism, and define $X$ by the Cartesian diagram
    \[
        \begin{tikzcd}
        X\arrow[r]\arrow[d,"\rho"']
        &B\arrow[d,"\lambda"]\\
        C\arrow[r,"\Phi"']
        &A.
        \end{tikzcd}
    \]
    Assume that $X$ is geometrically connected over $\FF_p$. Then:
    \begin{enumerate}
        \item[(i)] For every extension $K/\FF_p$, we have
        \[ X(K)=\left\{(c,b)\in C(K)\times B(K):\lambda(b)=\Phi(c)\right\} \]
        and $\rho(c,b)=c$;
        \item[(ii)] $X$ is a smooth projective curve with $\rho\colon X\to C$ a finite unramified cover of degree $\deg\lambda$;
        \item[(iii)] The group $\Delta:=\ker(\lambda)$ acts on $X$ by
        \[ T\cdot(c,b)=(c,b+T),\qquad T\in\Delta; \]
        \item[(iv)] The cover $\rho\colon X\to C$ is abelian with Galois group $\Delta$.
    \end{enumerate}
\end{lemma}

\begin{proof}
    Part (i) follows directly from the universal property of the fibre product. A $K$-point of $X$ is a pair $(c,b)\in C(K)\times B(K)$ satisfying $\Phi(c)=\lambda(b)$, and $\rho$ is the projection onto the first coordinate.

    Since $\lambda$ is a separable isogeny, it is finite, surjective and \'{e}tale. As these properties are base-change invariant (see \cite[Tags~01WL, 01S1 and 02GO]{StacksProject}), they are also true of $\rho$. Since $C$ is smooth over $\FF_p$, it follows that $X$ is smooth over $\FF_p$. Moreover, $\rho$ is finite and surjective, so $\dim X=\dim C=1$. Since a finite morphism is projective and $C$ is projective, $X$ is also.

    For every $c\in C(\overline{\FF}_p)$, the fibre above $c$ is
    \[ \rho^{-1}(c)(\overline{\FF}_p)=\left\{(c,b):b\in B(\overline{\FF}_p),\ \lambda(b)=\Phi(c)\right\}. \]
    The map $(c,b) \mapsto b$ sends this bijectively onto $\lambda^{-1}(\Phi(c))\subseteq B(\overline{\FF}_p)$. Since $\lambda$ is separable, this fibre contains exactly $\deg\lambda$ points. Hence $\deg\rho=\deg\lambda$. Finally, every \'{e}tale morphism is unramified, so $\rho$ is an unramified cover. This proves (ii).

    For $T\in\Delta$, translation by $T$ preserves $X$, since $\lambda(b+T)=\lambda(b)+\lambda(T)=\lambda(b)$. It therefore defines an automorphism of $X$ over $C$. If $(c,b)$ and $(c,b')$ lie in the same geometric fibre of $\rho$, then $\lambda(b'-b)=0$. Thus $T:=b'-b$ belongs to $\ker(\lambda)$. By the rationality assumption, $T\in\Delta$, and it is the unique element satisfying $T\cdot(c,b)=(c,b')$. Hence $\Delta$ acts simply transitively on every geometric fibre, proving (iii).

    Since $\lambda$ is separable and every point of its kernel is $\FF_p$-rational, $\#\Delta=\deg\lambda=\deg\rho$. The action above gives an injective homomorphism $\Delta\hookrightarrow\Aut_C(X)$. Since $X$ is geometrically connected and $\Delta$ acts simply transitively on every geometric fibre, \cite[Tag~03SF]{StacksProject} shows that $\rho$ is Galois and that the Galois group is $\Delta$. Finally, $\Delta$ is abelian because it is a subgroup of $B(\FF_p)$.
\end{proof}

\begin{remark}
    We warn the reader that the hypothesis in Lemma~\ref{lem:pullback_isogeny} that $X$ be geometrically connected is necessary.

    For example, let $E/\FF_5$ be the elliptic curve $y^2=x(x-1)(x-2)$. All points of $E[2]$ are $\FF_5$-rational, and the isogeny $[2]\colon E\to E$ is separable. Taking $A=B=C=E$ and $\lambda=\Phi=[2]$ in the above construction, we see there is an isomorphism $E\times E[2]\stackrel{\sim}{\to}X$, given by $(P,T)\mapsto(P,P+T)$. Consequently,
    \[ X\cong\coprod_{T\in E[2](\FF_5)}E \]
    has four geometric components.
\end{remark}

\subsection{Frobenius elements}\label{subsec:Frobenius}

Let $\rho\colon X\to C$ be an unramified abelian Galois cover with Galois group $\Gamma_{\rho}$. Let $\pi_X$ and $\pi_C$ denote the $p$-power Frobenius maps. Since $\rho$ is defined over $\FF_p$, we have $\rho\circ\pi_X=\pi_C\circ\rho$. Thus, if $c\in C(\FF_p)$, then $\pi_X$ preserves the geometric fibre above $c$.

Choose $\widetilde{c}\in\rho^{-1}(c)(\overline{\FF}_p)$. Since $\Gamma_\rho$ acts simply transitively on this fibre \cite[Tag~03SF]{StacksProject}, there is a unique $\gamma\in\Gamma_\rho$ such that $\gamma(\widetilde{c})=\pi_X(\widetilde{c})$. If $\widetilde{c}$ is replaced by $\delta(\widetilde{c})$ for some $\delta\in\Gamma_\rho$, then, since $\delta$ is defined over $\FF_p$,
\[ \pi_X\bigl(\delta(\widetilde{c})\bigr)=\delta\bigl(\pi_X(\widetilde{c})\bigr)=(\delta\gamma\delta^{-1})\bigl(\delta(\widetilde{c})\bigr). \]
Thus $\gamma$ is replaced by $\delta\gamma\delta^{-1}$. Since $\Gamma_\rho$ is abelian, $\gamma$ is independent of the chosen point above $c$.

\begin{definition}\label{def:Frobenius_element}
    Let $c$ be a point of $C(\FF_p)$. The element $\Fr^X_c\in\Gamma_\rho$ characterised by $\Fr^X_c(\widetilde{c})=\pi_X(\widetilde{c})$ is called the \emph{Frobenius element} of $c$ in the cover $X\to C$.
\end{definition}

We now compare Definition~\ref{def:Frobenius_element} with the usual function-field construction considered in \cite[Chapter 9]{RosenFunctionFields}. Write $K=\FF_p(C)$ and $L=\FF_p(X)$, and let $\fp_c$ be the degree-one prime of $K$ corresponding to $c\in C(\FF_p)$. Thus the residue field at the prime $\fp_c$ satisfies $\kappa(\fp_c)=\FF_p$. Choose a prime $\fP$ of $L$ above $\fp_c$. Since the cover is unramified, reduction induces an isomorphism
\[ D(\fP/\fp_c)\xrightarrow{\sim}\Gal\bigl(\kappa(\fP)/\FF_p\bigr), \]
where $D(\fP/\fp_c)$ is the decomposition group. The Galois group of the residue-field is cyclic and generated by the $p$-power Frobenius $a\mapsto a^p$. The Frobenius automorphism $(\fP,L/K)$ is defined to be the unique element of $D(\fP/\fp_c)$ corresponding to this generator \cite[pp.~121--122]{RosenFunctionFields}.

Replacing $\fP$ by another prime above $\fp_c$ conjugates $(\fP,L/K)$ \cite[Proposition~9.10]{RosenFunctionFields}. Since $L/K$ is abelian, this element is independent of the choice of $\fP$, and we denote it by $(\fp_c,L/K)$.

Since $\Gamma_\rho$ is abelian, the curve--function-field correspondence identifies it with $\Gal(L/K)$ via pullback $\gamma\mapsto\gamma^*$, where $\gamma^*(f)=f\circ\gamma$.

\begin{lemma}\label{lem:Frobenius_comparison}
    Under this identification, $\bigl(\Fr^X_c\bigr)^*=(\fp_c,L/K)$.
\end{lemma}

\begin{proof}
    Let $\fP$ be the prime of $L$ corresponding to the chosen geometric point $\widetilde{c}$ above $c$. The equality $\Fr^X_c(\widetilde{c})=\pi_X(\widetilde{c})$ implies that $(\Fr^X_c)^*$ preserves $\fP$ and induces $a\mapsto a^p$ on $\kappa(\fP)$. Since the cover is unramified, this characterises $(\fP,L/K)$, which equals $(\fp_c,L/K)$ because $L/K$ is abelian (see \cite[pp.~121--122]{RosenFunctionFields}).
\end{proof}

This comparison allows us to transfer the standard functoriality results of the function-field Frobenius $(\fp_c,L/K)$ to the elements $\textup{Fr}_{c}^{X}$ of Definition~\ref{def:Frobenius_element}.

We first fix the notation for quotient covers. As before, we write $\rho\colon X \to C$ for an unramified Galois cover over $\FF_p$ with Galois group $\Gamma_{\rho}$, and put $K=\FF_p(C)$, $L=\FF_p(X)$. For a subgroup $H\le\Gamma_\rho=\Gal(L/K)$, let $L^H$ be the fixed field of $H$. By Galois theory, $L/L^H$ is Galois with Galois group $H$. We define $X/H$ to be the smooth projective curve corresponding to $L^H$ under the curve--function-field correspondence. Since $\FF_p$ is algebraically closed in $L$, it is also algebraically closed in $L^H$, so $X/H$ is geometrically connected. The inclusion $L^H\hookrightarrow L$ induces an abelian unramified Galois cover $q_H\colon X\to X/H$ with Galois group $H$. Moreover, since $\Gamma_\rho$ is abelian, the inclusion $K\hookrightarrow L^H$ induces an unramified abelian Galois cover $\rho_H\colon X/H\to C$ with Galois \hbox{group $\Gamma_\rho/H$.}

\begin{lemma}\label{lem:Frobenius_functoriality}
    Let $c$ be a point of $C(\FF_p)$.
    \begin{enumerate}
        \item[(i)] Let $\rho\colon X\to C$ be an unramified abelian Galois cover with Galois group $\Gamma_\rho$, let $H$ be a subgroup of $\Gamma_\rho$ and consider the cover $X/H\to C$. Then
        \[ \Fr^{X/H}_c=\pr_H\bigl(\Fr^X_c\bigr), \]
        where $\pr_H\colon\Gamma_\rho\to\Gamma_\rho/H$ is the quotient map.
        \item[(ii)] For $i=1,2$, let $\rho_i\colon X_i\to C$ be an unramified abelian Galois cover with Galois group $\Gamma_i$. Suppose that $Z:=X_1\times_CX_2$ is geometrically connected. Then $Z\to C$ is an unramified abelian Galois cover with Galois group $\Gamma_1\times\Gamma_2$, and
        \[ \Fr^Z_c=\bigl(\Fr^{X_1}_c,\Fr^{X_2}_c\bigr). \]
    \end{enumerate}
\end{lemma}

\begin{proof}
    For (i), write $K=\FF_p(C)$, $L=\FF_p(X)$ and $M=L^H$. Then $M=\FF_p(X/H)$ and $\Gal(M/K)\simeq\Gamma_\rho/H$. Under this identification, the quotient map $\Gamma_\rho\to\Gamma_\rho/H$ corresponds to the restriction map $\Gal(L/K)\to\Gal(M/K)$. By \cite[Proposition~9.11]{RosenFunctionFields}, the restriction of the Frobenius automorphism of $L/K$ at $c$ is the Frobenius automorphism of $M/K$ at $c$. Lemma~\ref{lem:Frobenius_comparison} therefore gives part (i).

    For (ii), write $K=\FF_p(C)$ and $L_i=\FF_p(X_i)$ for $i=1,2$. The geometric connectedness of $Z$ implies that $L_1$ and $L_2$ are linearly disjoint over $K$. Hence $\FF_p(Z)=L_1L_2$ and
    \[ \Gal(L_1L_2/K)\simeq\Gal(L_1/K)\times\Gal(L_2/K)\simeq\Gamma_1\times\Gamma_2. \]
    Thus $Z\to C$ is an unramified abelian Galois cover with Galois group $\Gamma_1\times\Gamma_2$. By \cite[Proposition~9.11]{RosenFunctionFields}, the Frobenius automorphism of $L_1L_2/K$ restricts to the Frobenius automorphism of $L_i/K$ for each $i$. Under the preceding product decomposition, it is therefore
    \[ \Fr^Z_c=\bigl(\Fr^{X_1}_c,\Fr^{X_2}_c\bigr). \qedhere \]
\end{proof}

We conclude this subsection with a standard Chebotarev estimate which will be applied to the auxiliary covers in \S\ref{subsec:abelian_cover}, including a short proof for completeness.

\begin{lemma}\label{lem:Frobenius_Chebotarev}
    Let $\rho\colon X\to C$ be an unramified abelian Galois cover of smooth projective geometrically connected curves over $\FF_p$, with Galois group $\Gamma_\rho$, and suppose that $C$ has genus $g_C\ge1$. For every subgroup $H\le\Gamma_\rho$,
    \begin{equation*}
        \left| \#\{c\in C(\FF_p):\Fr^X_c\in H\} -\frac{\#H}{\#\Gamma_\rho}\#C(\FF_p) \right| \le(2g_C-2)\sqrt{p}.
    \end{equation*}
\end{lemma}

\begin{proof}
    Write $n=[\Gamma_\rho:H]$, $Y=X/H$ and $N_H=\#\{c\in C(\FF_p):\Fr^X_c\in H\}$. Then $Y$ is smooth, projective and geometrically connected, and $Y\to C$ is an unramified Galois cover of degree $n$ with Galois group $\Gamma_\rho/H$.

    Each fibre over $c\in C(\FF_p)$ contains either $n$ rational points or none. Indeed, $\Gamma_\rho/H$ acts transitively on its $n$ geometric points by automorphisms defined over $\FF_p$. If one point $y$ is rational, every other point is of the form $\delta(y)$ for some $\delta\in\Gamma_\rho/H$ and is therefore rational too.

    By definition, $\Fr^Y_c$ sends a chosen point $y \in Y(\overline{\FF}_{p})$ above $c$ to $\pi_Y(y)$. Since the action on the fibre is free, $\Fr^Y_c=1$ if and only if $\pi_Y(y)=y$, which is equivalent to $y$ being $\FF_p$-rational. By Lemma~\ref{lem:Frobenius_functoriality}, $\Fr^Y_c$ is the image of $\Fr^X_c$ in $\Gamma_\rho/H$, so it is trivial precisely when $\Fr^X_c\in H$. Consequently, exactly $N_H$ fibres contribute $n$ rational points each, giving $\#Y(\FF_p)=nN_H$.

    Riemann--Hurwitz gives $g_Y=1+n(g_C-1)$. Applying the relative Weil bound \cite[p.~468, (2)]{AubryPerret1995}, we obtain
    \begin{equation*}
        |nN_H-\#C(\FF_p)| =|\#Y(\FF_p)-\#C(\FF_p)| \le2(g_Y-g_C)\sqrt{p} =2(n-1)(g_C-1)\sqrt{p}.
    \end{equation*}
    Dividing by $n$ and using $1/n=\#H/\#\Gamma_\rho$, we obtain
    \begin{equation*}
        \left|N_H-\frac{\#H}{\#\Gamma_\rho}\#C(\FF_p)\right| \le2\left(1-\frac{1}{n}\right)(g_C-1)\sqrt{p} \le(2g_C-2)\sqrt{p},
    \end{equation*}
    where the last inequality uses $g_C\ge1$.
\end{proof}

\begin{remark}
    The condition $g_C\ge1$ in Lemma~\ref{lem:Frobenius_Chebotarev} imposes no additional restriction on non-trivial covers. Indeed, Riemann--Hurwitz gives $g_X-1=(g_C-1)\deg\rho$, so $g_C=0$ forces $\deg\rho=1$.
\end{remark}

\end{document}